\documentclass[preprint,12pt]{elsarticle}
\usepackage{amsmath,amssymb,amsthm,graphicx,xcolor,booktabs,array,float,xurl,microtype,etoolbox}
\biboptions{sort&compress}
\microtypesetup{shrink=30}
\AtBeginEnvironment{abstract}{\small}
\AtBeginEnvironment{keyword}{\small}
\numberwithin{equation}{section}
\newtheorem{theorem}{Theorem}
\newtheorem{proposition}{Proposition}
\theoremstyle{remark}
\newtheorem{remark}{Remark}
\providecommand{\doi}[1]{\url{https://doi.org/#1}}
\date{}
\makeatletter
\patchcmd{\pprintMaketitle}{\vskip36pt}{\vskip12pt}{}{}
\patchcmd{\MaketitleBox}{\vskip36pt}{\vskip12pt}{}{}
\let\jcp@originalappendix\appendix
\renewcommand{\appendix}{%
  \jcp@originalappendix
  \gdef\thesection{\Alph{section}}%
  \renewcommand{\@seccntformat}[1]{%
    \ifstrequal{##1}{section}{Appendix~}{}%
    \csname the##1\endcsname.\quad}}
\def\ps@pprintTitle{\let\@oddhead\@empty\let\@evenhead\@empty
  \def\@oddfoot{\footnotesize\itshape Preprint submitted to \@journal\hfil}
  \let\@evenfoot\@oddfoot}
\makeatother
\usepackage[hidelinks]{hyperref}
\hypersetup{pdftitle={Dissipation metrics for Onsager variational discretizations of L2-gradient geometric flows},
  pdfauthor={Sisheng Wang and Wei Jiang}}
\begin{document}
\begin{frontmatter}
\title{Dissipation metrics for Onsager variational discretizations of \texorpdfstring{$L^2$}{L2}-gradient geometric flows}
\author[wang]{Sisheng Wang}
\ead{sishengwang0407@163.com}
\author[wang,jiang]{Wei Jiang}
\ead{jiangwei1007@whu.edu.cn}
\address[wang]{School of Mathematics and Statistics, Wuhan University, Wuhan 430072, China.}
\address[jiang]{Hubei Key Laboratory of Computational Science,
Wuhan University, Wuhan 430072, China.}
\begin{abstract}
The choice of discrete dissipation metric strongly affects both shape
evolution and tangential mesh motion in parametric approximations of
geometric flows. We develop an Onsager variational framework that compares
five polygonal discretizations of planar $L^2$-gradient flows sharing a
common length energy. Full-velocity and vertex-normal metrics recover the
mass-lumped and consistent Dziuk schemes and the
Barrett--Garcke--N\"urnberg (BGN) scheme, whereas two edge-normal metrics
allow tangential redistribution with weak damping. We characterize all five
metric kernels and establish quadratic-form comparisons that quantify their
tangential penalty. For curve shortening flow, all five fully discrete
systems are uniquely solvable and unconditionally length-decreasing under a
common translation-kernel condition, with $O(N)$ solution cost for $N$
vertices. Area-preserving steps reduce to a scalar quadratic equation after
one linear factorization, admitting a locally unique, energy-decreasing
branch for sufficiently small time steps when the metric is positive
definite. For anisotropic curve shortening, an angular inequality ensures
discrete energy decay. For a frozen-coefficient planar Willmore step on a
regular polygon, we identify exact singular time steps at which solutions
become nonunique or fail to exist, together with a radial energy-growth
regime and a mesh-dependent consistency defect of the one-sided bending
energy. Numerical benchmarks confirm approximately second-order spatial
accuracy, area conservation near machine precision, and effective tangential
mesh redistribution in the tested examples.
\end{abstract}
\end{frontmatter}

\section{Introduction}
\label{intro}

Curvature-driven evolution of closed planar curves arises across materials
science~\cite{mullins1957theory,barrett2010finite-element,deck2005} and
image processing~\cite{deck2005,aubert2006,dolcetta2002}, motivating
extensive analytical and numerical
studies~\cite{barrett2020Parametric,deck2005,garcke2013Curvature}. Curve
shortening flow (CSF)---the canonical $L^2$-gradient flow of interfacial
length---serves as the foundational benchmark for parametric
discretizations~\cite{dzuik1990An,dziuk1994}:
\begin{equation}
  V_n = -\kappa \quad \text{on } \Gamma(t),
\end{equation}
where $\Gamma(t)\subset\mathbb{R}^2$ is a smooth closed curve, $V_n$ is
its outward normal velocity, and $\kappa$ is its curvature (positive on a
unit circle).

Parametric finite element methods (PFEMs) track $\Gamma(t)$ directly via a
moving parametrization~\cite{dziuk1994,barrett2007combined}, complementing
front-tracking~\cite{mayer2000} and crystalline
approaches~\cite{ushijima2004}. Since Dziuk's pioneering
work~\cite{dzuik1990An}, research has centered on discrete energy
stability, convergence, and tangential mesh quality. Barrett, Garcke, and
N\"urnberg (BGN)~\cite{barrett2007combined} recast CSF as the coupled
system
\begin{equation}\label{eq: BGN formulation}
  \partial_t\mathbf X \cdot \mathbf n = -\kappa, \qquad
  \kappa \mathbf n = -\partial_{ss}\mathbf X,
\end{equation}
where $\mathbf X(\cdot,t): I=[0,1]\to\mathbb{R}^2$ parametrizes $\Gamma(t)$,
$s$ is arclength, and $\mathbf n$ is the outward unit normal. Polygonal BGN
methods pair discrete energy stability with an implicit mesh
equidistribution mechanism~\cite{barrett2007combined,barrett2020Parametric},
while Elliott and Fritz~\cite{Elliott2017} analyzed tangential
reparametrization via DeTurck's trick. Because tangential velocity does not
alter the smooth geometric evolution, the discrete velocity metric offers a
principled tool for controlling mesh motion.

The same variational structure encompasses several key extensions:
area-preserving curve shortening flow
(AP-CSF)~\cite{taylor1994,mayer2000,bronsard1997,pei2023}, planar Willmore
flow (WF)~\cite{barrett2007,barrett2016computational}, and anisotropic
flows arising in solid-state dewetting and geometric
smoothing~\cite{bao2017,jiang2016,clarenz2000,andrews2001,weixiong2021}.
Their normal velocity laws are
\begin{equation}\label{eq:ani}
  V_n =
  \begin{cases}
    -(\kappa-\bar\kappa), & \text{AP-CSF},\\
    \partial_{ss}\kappa+\tfrac{1}{2}\kappa^3, & \text{WF},\\
    -\mu, & \text{ani-CSF},\\
    -(\mu-\bar\mu), & \text{ani-APCSF},
  \end{cases}
  \qquad
  \mu = \bigl[\gamma(\theta)+\gamma''(\theta)\bigr]\kappa,
\end{equation}
where $\bar\kappa$ and $\bar\mu$ denote curve averages of $\kappa$ and
$\mu$, $\theta$ is the outward-normal angle defined in
\eqref{eq:angle-convention}, and $\gamma\in C^2_{\mathrm{per}}(\mathbb{R})$
is a positive $2\pi$-periodic surface energy density ($\gamma\equiv 1$
recovers the isotropic flows). Structure-preserving PFEMs for these and
related flows have been actively developed in
\cite{Bao2021,Jiang2021,ushijima2004,pei2023,sakakibara2021}.

This paper compares discrete dissipation metrics within a unified Onsager
variational framework. At a fixed curve, the Onsager variational principle
(OVP) minimizes a Rayleighian over admissible velocities. Although the
intrinsic normal dissipation
$\Phi=\frac{1}{2}\int_{\Gamma(t)}V_n^2\,\mathrm{d}s$ and full-velocity
dissipation yield the same smooth normal motion, their polygonal
discretizations exhibit markedly different algebraic structures and mesh
dynamics. In particular, Liu and Xu formulated two semidiscrete Onsager
schemes: one projecting velocity onto each edge
normal~\cite[Eq.~(23)]{liu2024variationalv1} and one integrating the full
vector velocity~\cite[Eq.~(3.7)]{liu2024variational}. Here we compare both
full-velocity Dziuk metrics, the BGN vertex-normal metric, and two
edge-normal metrics (lumped and consistent) in a common fully discrete
setting. The classical Dziuk and BGN schemes serve as reference cases; our
main contributions are:
\begin{enumerate}
  \item \emph{Metric comparison and tangential damping:} We characterize
  all five metric kernels, establish Loewner-order comparisons, and
  quantify the weak tangential damping of the edge-normal metrics relative
  to full-velocity and vertex-normal metrics.
  \item \emph{Unified CSF and anisotropic theory:} We prove a common
  one-step solvability and unconditional length-dissipation theorem for all
  five CSF schemes with $O(N)$ direct complexity under a translation-kernel
  condition that holds on every simple closed polygon, and establish
  invertibility and an angular energy-decay condition for anisotropic CSF.
  \item \emph{Exact polygonal area conservation:} We reduce the
  area-preserving nonlinear step to a scalar quadratic equation after one
  $O(N)$ linear factorization and establish a locally unique,
  energy-decreasing branch for sufficiently small time steps.
  \item \emph{Limitations of frozen Willmore steps:} On regular polygons,
  we identify exact tangential and radial singular steps, a radial
  energy-growth regime, and a mesh-dependent consistency defect of the
  one-sided bending energy that is remedied by symmetric dual-length
  weighting.
\end{enumerate}

The remainder of the paper is organized as follows. Section~2 reviews the
Onsager principle, continuous $L^2$-gradient flows, and the Dziuk and BGN
formulations. Section~3 derives and analyzes the five polygonal CSF
schemes. Section~4 extends the framework to area-preserving, planar
Willmore, and anisotropic flows. Section~5 presents numerical benchmarks,
and Section~6 summarizes our conclusions.

\section{Preliminaries}

\subsection{Onsager variational principle}
Rooted in reciprocal relations for irreversible
processes~\cite{onsager1931a,onsager1931b} and widely applied in soft
matter and interfacial
dynamics~\cite{doi2011,doi2013,qian2006,xu2017,man2016,di2016,xu2016,jiang2019},
the Onsager variational principle governs a dissipative system with state
$\mathbf z(t)\in\mathbb R^d$, rate $\dot{\mathbf z}(t)$, differentiable
free energy $W(\mathbf z)$, and symmetric positive semidefinite dissipation
matrix $\mathbf Z(\mathbf z)$. At a fixed state, define the dissipation and
Rayleighian by
\begin{equation}
  \Phi(\mathbf z;\dot{\mathbf z})
  =\tfrac12\dot{\mathbf z}^{\mathsf T}\mathbf Z(\mathbf z)\dot{\mathbf z},
  \qquad
  \mathcal R(\mathbf z;\dot{\mathbf z})
  =\Phi(\mathbf z;\dot{\mathbf z})+\nabla W(\mathbf z)\cdot\dot{\mathbf z}.
\end{equation}
Minimizing $\mathcal R$ over $\dot{\mathbf z}$ with $\mathbf z$ fixed
yields the stationarity system
\begin{equation}\label{eq: onsager principle}
  \mathbf Z(\mathbf z)\dot{\mathbf z}=-\nabla W(\mathbf z),
\end{equation}
which determines a unique rate when $\mathbf Z$ is positive definite;
when $\mathbf Z$ is singular, minimizing rates exist if and only if
$\nabla W(\mathbf z)\perp\ker\mathbf Z$ (and are determined up to
$\ker\mathbf Z$). Every differentiable solution satisfies the
energy dissipation law
\begin{equation}
  \dot W = -\dot{\mathbf z}^{\mathsf T}\mathbf Z\dot{\mathbf z} = -2\Phi \leq 0.
\end{equation}
Throughout, we reserve $\mathcal R$ for an unconstrained Rayleighian and
$\mathcal L$ for a constrained Lagrangian with a Lagrange multiplier.

\subsection{Continuous geometric flows}
Consider a smooth periodic regular curve
$\mathbf X(\rho,t)=(x(\rho,t),y(\rho,t))^{\mathsf T}$, $\rho\in I=[0,1]$,
with $|\partial_\rho\mathbf X|>0$ and counterclockwise orientation when
enclosing a domain. Let $\partial_s = |\partial_\rho\mathbf X|^{-1}\partial_\rho$
and $\mathbf t = \partial_s\mathbf X$. Using $\mathbf v^\perp=(-v_2,v_1)^{\mathsf T}$,
we adopt the conventions
\begin{equation}\label{eq:angle-convention}
  \mathbf n = -\mathbf t^\perp = (\sin\theta,\cos\theta)^{\mathsf T},
  \qquad \kappa = -\partial_{ss}\mathbf X\cdot\mathbf n,
\end{equation}
so that $\kappa=1/r$ on a counterclockwise circle of radius $r$ and
$\theta$ is measured clockwise from the positive $y$-axis modulo $2\pi$.
All planar $L^2$-gradient flows considered here share the intrinsic
normal-velocity dissipation
\begin{equation}\label{eq:CSF df}
  \Phi = \frac{1}{2}\int_{\Gamma(t)} V_n^2\,\mathrm{d}s,
  \qquad V_n = \partial_t\mathbf X\cdot\mathbf n.
\end{equation}
Standard curve-transport identities~\cite{bansch2023} yield the rates of
change of the geometric energies below; minimizing
$\mathcal R=\Phi+\dot W$ with respect to $V_n$ (while leaving tangential
reparametrization free) gives each flow:
\begin{itemize}
  \item \emph{Curve shortening flow (CSF):} For the length functional
  \begin{equation}\label{eq:CSF E}
    L = \int_{\Gamma(t)} 1\,\mathrm{d}s, \qquad
    \dot L = \int_{\Gamma(t)} V_n\kappa\,\mathrm{d}s,
  \end{equation}
  minimizing $\mathcal R = \Phi + \dot L$ gives $V_n = -\kappa$.
  \item \emph{Area-preserving CSF (AP-CSF):} Since the signed enclosed area
  satisfies $\dot A = \int_{\Gamma(t)} V_n\,\mathrm{d}s$, enforcing
  $\dot A=0$ via $\mathcal L = \Phi + \dot L + \lambda\dot A$ gives
  $V_n+\kappa+\lambda=0$ and $\lambda=-\bar\kappa$, hence
  $V_n=-(\kappa-\bar\kappa)$.
  \item \emph{Planar Willmore flow (WF):} For the elastic bending energy
  \begin{equation}
    W_{\mathrm b}(\Gamma(t)) = \frac{1}{2}\int_{\Gamma(t)}\kappa^2\,\mathrm{d}s,
    \qquad
    \dot W_{\mathrm b} = \int_{\Gamma(t)}\bigl(-\partial_{ss}\kappa-\tfrac12\kappa^3\bigr)V_n\,\mathrm{d}s,
  \end{equation}
  minimizing $\mathcal R = \Phi + \dot W_{\mathrm b}$ gives
  $V_n = \partial_{ss}\kappa+\tfrac12\kappa^3$ (for a circle of radius $R$,
  $\dot R = 1/(2R^3)$).
  \item \emph{Anisotropic flows (ani-CSF and ani-APCSF):} For a positive
  density $\gamma\in C^2_{\mathrm{per}}(\mathbb R)$,
  \begin{equation}
    W_\gamma = \int_{\Gamma(t)}\gamma(\theta)\,\mathrm{d}s, \qquad
    \dot W_\gamma = \int_{\Gamma(t)} V_n\mu\,\mathrm{d}s, \qquad
    \mu = \bigl[\gamma(\theta)+\gamma''(\theta)\bigr]\kappa.
  \end{equation}
  Minimizing $\Phi+\dot W_\gamma$ yields $V_n=-\mu$ (ani-CSF), and
  imposing $\dot A=0$ yields $V_n=-(\mu-\bar\mu)$ (ani-APCSF).
\end{itemize}
For every smooth evolution above, $\dot W = -2\Phi \leq 0$.

\subsection{Polygonal notation and the Dziuk formulation}
Let $h=1/N$ ($N\geq 3$), $\rho_i=(i-1)h$ ($i=1,\ldots,N+1$), and
$I_i=[\rho_i,\rho_{i+1}]$, with endpoints of $I=[0,1]$ identified. The
periodic piecewise-linear finite element space is
$\mathcal V_h=\{v\in C^0(I): v|_{I_i}\in\mathbb P_1,\ v(0)=v(1)\}$.
A polygonal curve $\Gamma_h(t)=\mathbf X_h(I,t)$ with
$\mathbf X_h\in[\mathcal V_h]^2$ is represented by its vertices
$\mathbf X_i(t)=\mathbf X_h(\rho_i,t)\in\mathbb R^2$ stacked as
$\mathbf x(t)=(\mathbf X_1^{\mathsf T},\ldots,\mathbf X_N^{\mathsf T})^{\mathsf T}\in\mathbb R^{2N}$,
with velocities $\mathbf U_i=\dot{\mathbf X}_i$ and
$\mathbf u=\dot{\mathbf x}$. All vertex and edge indices are periodic
modulo $N$. On each oriented edge $\Gamma_{h,i}=\mathbf X_h(I_i,t)$, set
\begin{equation}\label{eq:notation-edges}
  \mathbf q_i=\mathbf X_{i+1}-\mathbf X_i,\qquad
  \ell_i=|\mathbf q_i|>0,\qquad
  \mathbf t_i=\mathbf q_i/\ell_i,\qquad
  \mathbf n_i=-\mathbf t_i^\perp.
\end{equation}
Let $\mathbf n_h|_{I_i}=\mathbf n_i$ and
$\partial_s^h = |\partial_\rho\mathbf X_h|^{-1}\partial_\rho$. We define
the exact and mass-lumped polygonal inner products by
\begin{equation}\label{eq:notation-products}
  \langle f,g\rangle_h = \int_I f\cdot g\,|\partial_\rho\mathbf X_h|\,\mathrm{d}\rho,
  \qquad
  \langle f,g\rangle_h^{\mathrm L}
  = \tfrac12\sum_{i=1}^N\ell_i\bigl[(f\cdot g)(\rho_i^+)+(f\cdot g)(\rho_{i+1}^-)\bigr],
\end{equation}
where one-sided traces permit the piecewise constant normal $\mathbf n_h$.
For time step $\tau>0$ and $t_m=m\tau$, superscript $m$ marks quantities at
$t_m$ ($\mathbf x^m$, $\mathbf q_i^m$, $\ell_i^m$, $\mathbf n_i^m$,
$\langle\cdot,\cdot\rangle_m$, $\partial_s^m$), and we write
\begin{equation}\label{eq:notation-time}
  \Delta\mathbf x^{m+1}=\mathbf x^{m+1}-\mathbf x^m,
  \qquad \mathbf u^{m+1}=\Delta\mathbf x^{m+1}/\tau,
  \qquad \mathbf U_i^{m+1}=(\mathbf X_i^{m+1}-\mathbf X_i^m)/\tau.
\end{equation}
For any discrete functional $F_h(\mathbf x)$, $\nabla_i F_h=\partial F_h/\partial\mathbf X_i$
denotes its $i$th planar gradient block and $F_h^m:=F_h(\mathbf x^m)$.

Dziuk's full-velocity CSF formulation~\cite{dziuk1994} writes
$\partial_t\mathbf X = \partial_{ss}\mathbf X$. Its mass-lumped
semidiscrete PFEM seeks $\mathbf X_h(\cdot,t)\in[\mathcal V_h]^2$ such that
\begin{equation}\label{eq:semiPFEMDziuk}
  \langle\partial_t\mathbf X_h,\boldsymbol\omega_h\rangle_h^{\mathrm L}
  +\langle\partial_s^h\mathbf X_h,\partial_s^h\boldsymbol\omega_h\rangle_h = 0,
  \qquad \forall\boldsymbol\omega_h\in[\mathcal V_h]^2,
\end{equation}
whose nodal form is
$\tfrac12(\ell_i+\ell_{i-1})\dot{\mathbf X}_i = \mathbf q_i/\ell_i - \mathbf q_{i-1}/\ell_{i-1}$.
Freezing the geometric coefficients at $t_m$ gives the linear
\textbf{Dziuk scheme I}:
\begin{equation}\label{eq:fullPFEMDziuk}
  \tfrac12(\ell_i^m+\ell_{i-1}^m)\mathbf U_i^{m+1}
  = \frac{\mathbf q_i^{m+1}}{\ell_i^m}
   -\frac{\mathbf q_{i-1}^{m+1}}{\ell_{i-1}^m},
  \qquad i=1,\ldots,N.
\end{equation}

\subsection{BGN formulation}
The semidiscrete BGN formulation~\cite{barrett2007combined,barrett2020Parametric}
seeks $(\mathbf X_h,\kappa_h)\in[\mathcal V_h]^2\times\mathcal V_h$ satisfying
\begin{equation}\label{eq:BGNsemiPFEM}
  \begin{aligned}
    \langle\partial_t\mathbf X_h,\varphi_h\mathbf n_h\rangle_h^{\mathrm L}
    +\langle\kappa_h,\varphi_h\rangle_h^{\mathrm L}&=0,
    &&\forall\varphi_h\in\mathcal V_h,\\
    \langle\kappa_h\mathbf n_h,\boldsymbol\omega_h\rangle_h^{\mathrm L}
    -\langle\partial_s^h\mathbf X_h,\partial_s^h\boldsymbol\omega_h\rangle_h&=0,
    &&\forall\boldsymbol\omega_h\in[\mathcal V_h]^2.
  \end{aligned}
\end{equation}
With $\kappa_i=\kappa_h(\rho_i)$ and
$\widetilde{\mathbf N}_i=\ell_{i-1}\mathbf n_{i-1}+\ell_i\mathbf n_i$, the
nodal equations read
\begin{equation}\label{eq:2BGN}
  \dot{\mathbf X}_i\cdot\widetilde{\mathbf N}_i + (\ell_i+\ell_{i-1})\kappa_i = 0,
  \qquad
  \widetilde{\mathbf N}_i\kappa_i + 2\left(\frac{\mathbf q_i}{\ell_i}-\frac{\mathbf q_{i-1}}{\ell_{i-1}}\right) = 0.
\end{equation}
Freezing $\mathbf n_h^m$ and the arclength weights at $t_m$ yields the
fully discrete \textbf{BGN scheme}: find
$(\mathbf X_h^{m+1},\kappa_h^{m+1})\in[\mathcal V_h]^2\times\mathcal V_h$
such that
\begin{equation}\label{eq: fullBGN PFEM}
  \begin{aligned}
    \left\langle\frac{\mathbf X_h^{m+1}-\mathbf X_h^m}{\tau},
                \varphi_h\mathbf n_h^m\right\rangle_m^{\mathrm L}
    +\langle\kappa_h^{m+1},\varphi_h\rangle_m^{\mathrm L}&=0,\\
    \langle\kappa_h^{m+1}\mathbf n_h^m,\boldsymbol\omega_h\rangle_m^{\mathrm L}
    -\langle\partial_s^m\mathbf X_h^{m+1},\partial_s^m\boldsymbol\omega_h\rangle_m&=0,
  \end{aligned}
\end{equation}
for all $\varphi_h\in\mathcal V_h$ and $\boldsymbol\omega_h\in[\mathcal V_h]^2$.
For numerical comparison in Section~5, setting
$\mathcal B^m(\varphi_h)=\bigl\langle(\mathbf X_h^{m+1}-\mathbf X_h^m)/\tau,\varphi_h\mathbf n_h^m\bigr\rangle_m^{\mathrm L}$
and replacing the first equation in \eqref{eq: fullBGN PFEM} yields
standard curvature-based BGN variants for AP-CSF and planar Willmore
flow~\cite{barrett2007,pei2023,Bao2021}:
\begin{equation}\label{eq: BGN APCSF WF full}
  \mathcal B^m(\varphi_h)
  = \begin{cases}
    -\langle\kappa_h^{m+1}-\bar\kappa_h^{m+1;m},\varphi_h\rangle_m^{\mathrm L}, & \text{AP-CSF},\\[.35em]
    -\langle\partial_s^m\kappa_h^{m+1},\partial_s^m\varphi_h\rangle_m
    +\tfrac12\langle(\kappa_h^m)^3,\varphi_h\rangle_m^{\mathrm L}, & \text{WF},
  \end{cases}
\end{equation}
where $\bar\kappa_h^{m+1;m}=\langle\kappa_h^{m+1},1\rangle_m/\langle 1,1\rangle_m$.
Note that the AP-CSF variant enforces only a linearized area constraint and
need not conserve the exact polygonal area.

\section{Numerical schemes for curve shortening flow}

\begin{figure}[htbp]
  \centering
  \includegraphics[width=0.92\linewidth]{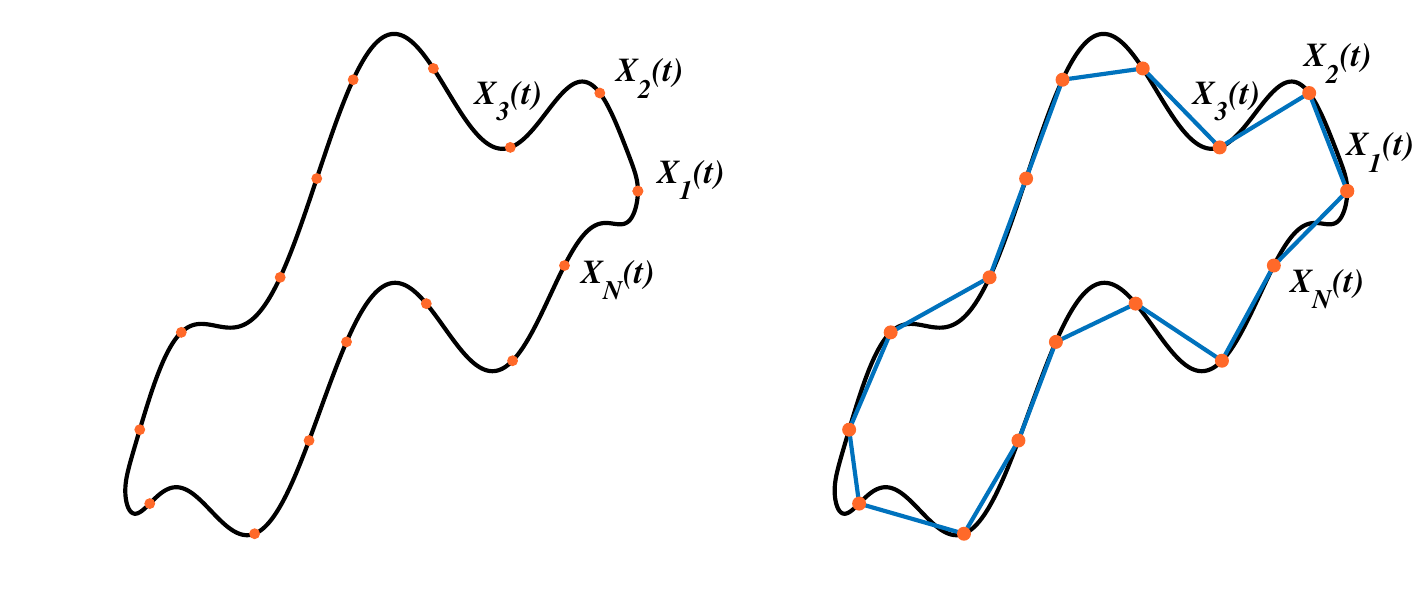}
  \caption{Marker points on the curve and the polygon formed by these points.}
  \label{fig:markerpoint}
\end{figure}

We derive five polygonal CSF discretizations by varying the dissipation
metric while keeping the same polygonal length energy
(Fig.~\ref{fig:markerpoint}):
\begin{equation}\label{eq:dzuik CSF dissipation function}
  L_h(\mathbf x) = \sum_{i=1}^N \ell_i,
  \qquad
  \nabla_i L_h(\mathbf x) = -\frac{\mathbf q_i}{\ell_i}+\frac{\mathbf q_{i-1}}{\ell_{i-1}},
  \qquad i=1,\ldots,N.
\end{equation}
For any quadratic discrete dissipation $\Phi_h(\mathbf x;\mathbf u)$, the
Onsager principle gives the stationarity equations
\begin{equation}\label{eq: csf onsager principle}
  \frac{\partial \Phi_h}{\partial \dot{\mathbf X}_i}
  = -\nabla_i L_h(\mathbf x)
  = \frac{\mathbf q_i}{\ell_i}-\frac{\mathbf q_{i-1}}{\ell_{i-1}},
  \qquad i=1,\ldots,N.
\end{equation}

\subsection{Full-velocity metrics: Dziuk schemes I and II}
Penalizing the full vertex velocity via edge-wise trapezoidal quadrature
gives
\begin{equation}
  \Phi_{\mathrm D,1,h}
  = \frac{1}{4}\sum_{i=1}^N\ell_i
      \bigl(|\dot{\mathbf X}_i|^2+|\dot{\mathbf X}_{i+1}|^2\bigr).
\end{equation}
Applying \eqref{eq: csf onsager principle} immediately yields the
mass-lumped semidiscrete Dziuk scheme
$\tfrac12(\ell_i+\ell_{i-1})\dot{\mathbf X}_i = \mathbf q_i/\ell_i-\mathbf q_{i-1}/\ell_{i-1}$,
and freezing the geometric coefficients recovers \textbf{Dziuk scheme I}
\eqref{eq:fullPFEMDziuk}.

Alternatively, integrating the linearly interpolated edge velocity
$(1-\xi)\dot{\mathbf X}_i+\xi\dot{\mathbf X}_{i+1}$ ($\xi\in[0,1]$)
exactly yields the consistent full-velocity dissipation
\begin{equation}\label{eq:NMLdzuik CSF dissipation function}
  \Phi_{\mathrm D,2,h}
  = \frac{1}{6}\sum_{i=1}^N\ell_i
     \bigl(|\dot{\mathbf X}_i|^2+|\dot{\mathbf X}_{i+1}|^2
           +\dot{\mathbf X}_i\cdot\dot{\mathbf X}_{i+1}\bigr).
\end{equation}
Stationarity \eqref{eq: csf onsager principle} gives the consistent-mass
semidiscrete Dziuk scheme~\cite{dziuk1994} (which coincides with the
unpenalized full-velocity system of Liu and
Xu~\cite[Eq.~(3.7)]{liu2024variational}):
\begin{equation}\label{eq:NMLdzuikscheme}
  \ell_i\dot{\mathbf X}_{i+1}+2(\ell_i+\ell_{i-1})\dot{\mathbf X}_i
  +\ell_{i-1}\dot{\mathbf X}_{i-1}
  = 6\left(\frac{\mathbf q_i}{\ell_i}-\frac{\mathbf q_{i-1}}{\ell_{i-1}}\right),
  \qquad i=1,\ldots,N.
\end{equation}
Freezing the geometric coefficients at $t_m$ yields \textbf{Dziuk scheme II}:
\begin{equation}\label{eq:NMLdzuik fulldiscrete}
  \begin{split}
    &\ell_i^m\mathbf U_{i+1}^{m+1}+2(\ell_i^m+\ell_{i-1}^m)\mathbf U_i^{m+1}
     +\ell_{i-1}^m\mathbf U_{i-1}^{m+1}\\
    &\hspace{18mm}= 6\left(\frac{\mathbf q_i^{m+1}}{\ell_i^m}-\frac{\mathbf q_{i-1}^{m+1}}{\ell_{i-1}^m}\right),
    \qquad i=1,\ldots,N.
  \end{split}
\end{equation}

\subsection{Vertex-normal metric: the BGN scheme}
Define the weighted vertex normal~\cite{barrett2020Parametric}
\begin{equation}\label{eq: ViNi of BGN}
  \mathbf N_i = \frac{\widetilde{\mathbf N}_i}{\ell_i+\ell_{i-1}}
  = \frac{\ell_{i-1}\mathbf n_{i-1}+\ell_i\mathbf n_i}{\ell_i+\ell_{i-1}},
  \qquad i=1,\ldots,N,
\end{equation}
and the lumped vertex-normal dissipation
\begin{equation}
  \Phi_{\mathrm{BGN},h}
  = \frac{1}{4}\sum_{i=1}^N
    \Bigl[(\dot{\mathbf X}_i\cdot\mathbf N_i)^2
         +(\dot{\mathbf X}_{i+1}\cdot\mathbf N_{i+1})^2\Bigr]\ell_i.
\end{equation}
Stationarity \eqref{eq: csf onsager principle} yields
\begin{equation}\label{eq:differenceBGN}
  \frac{(\dot{\mathbf X}_i\cdot\widetilde{\mathbf N}_i)\widetilde{\mathbf N}_i}{2(\ell_i+\ell_{i-1})}
  = \frac{\mathbf q_i}{\ell_i}-\frac{\mathbf q_{i-1}}{\ell_{i-1}},
  \qquad i=1,\ldots,N,
\end{equation}
which coincides with \eqref{eq:2BGN} upon eliminating $\kappa_i$; freezing
coefficients at $t_m$ recovers the fully discrete \textbf{BGN scheme}
\eqref{eq: fullBGN PFEM}. Unlike the Dziuk ODEs, the semidiscrete BGN
system has a singular metric and forms a differential--algebraic system
whose curvature relation enforces equal incident edge lengths at
nonstraight vertices; its fully discrete counterpart is nevertheless
directly solvable under Theorem~\ref{thm2}.

\subsection{Edge-normal metrics: Schemes I and II}
Projecting the linearly interpolated edge velocity onto the piecewise
constant edge normal $\mathbf n_i$ gives endpoint traces
$\dot{\mathbf X}_i\cdot\mathbf n_i$ and $\dot{\mathbf X}_{i+1}\cdot\mathbf n_i$
on $\Gamma_{h,i}$. Applying edge-wise trapezoidal quadrature yields the
lumped edge-normal dissipation
\begin{equation}\label{eq:our dissipation function}
  \Phi_{1,h} = \frac{1}{4}\sum_{i=1}^N
    \Bigl[(\dot{\mathbf X}_i\cdot\mathbf n_i)^2
         +(\dot{\mathbf X}_{i+1}\cdot\mathbf n_i)^2\Bigr]\ell_i.
\end{equation}
With $\mathbf g_i(\mathbf v)=\ell_i(\mathbf v\cdot\mathbf n_i)\mathbf n_i$
(and $\mathbf g_i^m$ evaluated at $t_m$), \eqref{eq: csf onsager principle}
and frozen-coefficient time stepping give the semidiscrete equation
$\mathbf g_i(\dot{\mathbf X}_i)+\mathbf g_{i-1}(\dot{\mathbf X}_i)
=2(\mathbf q_i/\ell_i-\mathbf q_{i-1}/\ell_{i-1})$ and the fully discrete
\textbf{Scheme I}:
\begin{equation}\label{eq:our fulldiscrete scheme}
  \mathbf g_i^m(\mathbf U_i^{m+1})+\mathbf g_{i-1}^m(\mathbf U_i^{m+1})
  = 2\left(\frac{\mathbf q_i^{m+1}}{\ell_i^m}-\frac{\mathbf q_{i-1}^{m+1}}{\ell_{i-1}^m}\right),
  \qquad i=1,\ldots,N.
\end{equation}

Evaluating the edge integral of $V_{n,h}^2$ exactly yields the consistent
edge-normal dissipation~\cite[Eq.~(23)]{liu2024variationalv1}:
\begin{equation}\label{eq:Xu CSF dissipation function}
  \Phi_{2,h}
  = \frac{1}{6}\sum_{i=1}^N\ell_i
    \bigl[(\dot{\mathbf X}_i\cdot\mathbf n_i)^2
         +(\dot{\mathbf X}_{i+1}\cdot\mathbf n_i)^2
         +(\dot{\mathbf X}_i\cdot\mathbf n_i)(\dot{\mathbf X}_{i+1}\cdot\mathbf n_i)\bigr].
\end{equation}
Setting $\mathbf f_i(\mathbf v,\mathbf w)=\ell_i[(2\mathbf v+\mathbf w)\cdot\mathbf n_i]\mathbf n_i$
(with frozen version $\mathbf f_i^m$), stationarity gives
$\mathbf f_i(\dot{\mathbf X}_i,\dot{\mathbf X}_{i+1})
+\mathbf f_{i-1}(\dot{\mathbf X}_i,\dot{\mathbf X}_{i-1})
=6(\mathbf q_i/\ell_i-\mathbf q_{i-1}/\ell_{i-1})$, and the fully
discrete \textbf{Scheme II} reads
\begin{equation}\label{eq:Xu fulldiscrete}
  \begin{split}
    &\mathbf f_i^m(\mathbf U_i^{m+1},\mathbf U_{i+1}^{m+1})
     +\mathbf f_{i-1}^m(\mathbf U_i^{m+1},\mathbf U_{i-1}^{m+1})\\
    &\hspace{18mm}= 6\left(\frac{\mathbf q_i^{m+1}}{\ell_i^m}-\frac{\mathbf q_{i-1}^{m+1}}{\ell_{i-1}^m}\right),
    \qquad i=1,\ldots,N.
  \end{split}
\end{equation}

\subsection{Metric comparison and unified one-step analysis}

\begin{proposition}[Quadratic dissipation metrics]\label{prop:metrics}
Assume $\ell_i>0$ for all $i$. Each dissipation
$\Phi_h\in\{\Phi_{\mathrm D,1,h},\Phi_{\mathrm D,2,h},
\Phi_{\mathrm{BGN},h},\Phi_{1,h},\Phi_{2,h}\}$ has the quadratic form
\begin{equation}\label{eq:metric-matrix}
  \Phi_h(\mathbf x;\mathbf u)=\tfrac12\mathbf u^{\mathsf T}\mathbf M(\mathbf x)\mathbf u,
  \qquad \mathbf M=\mathbf M^{\mathsf T}\succeq 0,
\end{equation}
with $\mathbf M\in\{\mathbf M_{\mathrm D,1},\mathbf M_{\mathrm D,2},
\mathbf M_{\mathrm{BGN}},\mathbf M_1,\mathbf M_2\}$ having nonzero
$2\times 2$ blocks (with $w_i=(\ell_{i-1}+\ell_i)/2$ and
$\mathbf P_i=\mathbf n_i\mathbf n_i^{\mathsf T}$, completed by symmetry and
periodicity):
\begin{align}
  (\mathbf M_{\mathrm D,1})_{ii}&=w_i\mathbf I_2, &
  (\mathbf M_{\mathrm{BGN}})_{ii}&=w_i\mathbf N_i\mathbf N_i^{\mathsf T},\nonumber\\
  (\mathbf M_{\mathrm D,2})_{ii}&=\tfrac23 w_i\mathbf I_2, &
  (\mathbf M_{\mathrm D,2})_{i,i+1}&=\tfrac16\ell_i\mathbf I_2,\nonumber\\
  (\mathbf M_1)_{ii}&=\tfrac12(\ell_{i-1}\mathbf P_{i-1}+\ell_i\mathbf P_i), & &\nonumber\\
  (\mathbf M_2)_{ii}&=\tfrac13(\ell_{i-1}\mathbf P_{i-1}+\ell_i\mathbf P_i), &
  (\mathbf M_2)_{i,i+1}&=\tfrac16\ell_i\mathbf P_i.
\end{align}
Both Dziuk matrices are positive definite. The BGN matrix is singular with
$\ker\mathbf M_{\mathrm{BGN}}=\{\mathbf u:\mathbf U_i\cdot\mathbf N_i=0\ \forall i\}$.
The edge-normal matrices share the kernel
\begin{equation}\label{eq:edge-kernel}
  \ker\mathbf M_1=\ker\mathbf M_2
  =\{\mathbf u:\mathbf U_i\cdot\mathbf n_{i-1}=\mathbf U_i\cdot\mathbf n_i=0\ \forall i\},
\end{equation}
so either edge-normal matrix is positive definite if and only if the two
incident normals at every vertex are linearly independent.
\end{proposition}
\begin{proof}
Expanding the quadratic forms gives the listed blocks and shows positive
semidefiniteness. For $\mathbf M_2$, the integral of the square of a linear
scalar function on an edge vanishes if and only if both endpoint traces
$\mathbf U_i\cdot\mathbf n_i$ and $\mathbf U_{i+1}\cdot\mathbf n_i$ vanish;
this coincides with the zero set of $\mathbf M_1$, proving
\eqref{eq:edge-kernel}. The remaining kernel statements follow immediately
from the block formulas.
\end{proof}

\begin{remark}[Metric ordering and tangential damping]\label{rem:metric-comparison}
At any fixed polygon, direct expansion of the quadratic forms establishes
the Loewner-order inequalities
\begin{equation}\label{eq:metric-comparisons}
  \tfrac13\mathbf M_1\preceq\mathbf M_2\preceq\mathbf M_1,
  \qquad \mathbf M_{\mathrm{BGN}}\preceq\mathbf M_1,
  \qquad \tfrac13\mathbf M_{\mathrm D,1}\preceq\mathbf M_{\mathrm D,2}\preceq\mathbf M_{\mathrm D,1}.
\end{equation}
More transparently, consider a single vertex $i$ with equal incident edge
lengths $\ell_{i-1}=\ell_i=\ell$ and turning angle $\varphi_i\in[0,\pi)$
between $\mathbf n_{i-1}$ and $\mathbf n_i$. The $2\times 2$ diagonal block
$(\mathbf M_1)_{ii}=\tfrac12\ell(\mathbf P_{i-1}+\mathbf P_i)$ has
eigenvalues $\ell\cos^2(\varphi_i/2)$ along the normal bisector and
$\ell\sin^2(\varphi_i/2)$ along the discrete tangent, while
$(\mathbf M_2)_{ii}=\tfrac23(\mathbf M_1)_{ii}$. Consequently, for a
velocity supported at vertex $i$ (with $\mathbf U_j=\mathbf 0$ for
$j\ne i$), the ratio of tangential to normal dissipation cost is
\begin{equation}
  \frac{\text{tangential cost}}{\text{normal cost}}
  = \begin{cases}
    1, & \text{Dziuk I and II},\\
    0, & \text{BGN},\\
    \tan^2(\varphi_i/2), & \text{Schemes I and II}.
  \end{cases}
\end{equation}
On a regular $C^3$ curve with curvature $\kappa_i$,
$\varphi_i=|\kappa_i|\ell+O(\ell^2)$, so the edge-normal tangential
penalty satisfies $\tan^2(\varphi_i/2)=\tfrac14\kappa_i^2\ell^2+O(\ell^3)$
(scaling as $O(\ell^2)$ for bounded curvature and $O(\ell^4)$ at an
inflection point): much weaker than Dziuk's
$O(1)$ full-velocity penalty, yet softly regularized compared to BGN's
zero tangential penalty. On a regular polygon undergoing radial motion,
adjacent normal projections are equal and
$\mathbf U_i\cdot(\mathbf n_{i-1}-\mathbf n_i)=0$, explaining why BGN,
Scheme~I, and Scheme~II produce identical regular-polygon evolutions while
differing on general curves.
\end{remark}

Table~\ref{tab:metrics_summary} summarizes the properties of the five CSF
discretizations.

\begin{table}[htbp]
\centering
\caption{Velocity metrics, kernels, one-step symmetric positive definiteness (SPD) conditions, and local tangential-to-normal penalty ratios (for equal incident edges with turning angle $\varphi_i<\pi$, Remark~\ref{rem:metric-comparison}) of the five CSF schemes with $\ell_i^m>0$.}
\label{tab:metrics_summary}
\footnotesize
\setlength{\tabcolsep}{4pt}
\renewcommand{\arraystretch}{1.15}
\begin{tabular}{@{}llll@{}}
\toprule
Scheme & Metric structure & One-step SPD condition & Penalty ratio \\
\midrule
Dziuk I & Block diagonal ($\ker=\{0\}$) & None & $1$ \\
Dziuk II & Cyclic block tridiagonal ($\ker=\{0\}$) & None & $1$ \\
BGN & Block diagonal, rank $\le N$ & $\operatorname{span}\{\mathbf N_i^m\}=\mathbb R^2$ & $0$ \\
Scheme I & Block diagonal & $\operatorname{span}\{\mathbf n_i^m\}=\mathbb R^2$ & $\tan^2(\varphi_i/2)$ \\
Scheme II & Cyclic block tridiagonal & $\operatorname{span}\{\mathbf n_i^m\}=\mathbb R^2$ & $\tan^2(\varphi_i/2)$ \\
\bottomrule
\end{tabular}
\end{table}

\begin{theorem}[Semidiscrete energy dissipation]\label{thm1}
For any differentiable solution $\mathbf x(t)$ (with $\ell_i(t)>0$) of one
of the five semidiscrete CSF systems $\mathbf M(\mathbf x)\dot{\mathbf x}=-\nabla L_h(\mathbf x)$,
\begin{equation}
  \frac{\mathrm dL_h}{\mathrm{d}t}
  = -\dot{\mathbf x}^{\mathsf T}\mathbf M(\mathbf x)\dot{\mathbf x}
  = -2\Phi_h \leq 0.
\end{equation}
\end{theorem}
\begin{proof}
Taking the inner product of $\mathbf M(\mathbf x)\dot{\mathbf x}=-\nabla L_h(\mathbf x)$
with $\dot{\mathbf x}$ and using $\mathbf M\succeq 0$ from
Proposition~\ref{prop:metrics} gives the result directly.
\end{proof}

To analyze the fully discrete steps uniformly, define the symmetric cyclic
block-tridiagonal stiffness matrix $\mathbf K^m\in\mathbb R^{2N\times 2N}$
by
\begin{equation}\label{eq:stiffness}
  \begin{aligned}
    \mathbf y^{\mathsf T}\mathbf K^m\mathbf z
    &= \sum_{i=1}^N\frac{(\mathbf Y_{i+1}-\mathbf Y_i)\cdot(\mathbf Z_{i+1}-\mathbf Z_i)}{\ell_i^m},\\
    (\mathbf K^m\mathbf y)_i
    &= \frac{\mathbf Y_i-\mathbf Y_{i-1}}{\ell_{i-1}^m}
      +\frac{\mathbf Y_i-\mathbf Y_{i+1}}{\ell_i^m}.
  \end{aligned}
\end{equation}
All five fully discrete CSF schemes then share the unified linear system
\begin{equation}\label{eq:fulldiscrete}
  \mathbf M^m\frac{\mathbf x^{m+1}-\mathbf x^m}{\tau}+\mathbf K^m\mathbf x^{m+1} = 0,
\end{equation}
where $\mathbf M^m=\mathbf M(\mathbf x^m)$ (for BGN, after eliminating
$\kappa_h^{m+1}$).

\begin{theorem}[One-step solvability and energy dissipation]\label{thm2}
Let $m\geq 0$, $\tau>0$, and $\ell_i^m>0$ for all $i$. The step
\eqref{eq:fulldiscrete} has a unique solution if and only if
\begin{equation}\label{eq:translation-kernel}
  \ker\mathbf M^m\cap\mathcal T=\{0\},
  \qquad
  \mathcal T=\{(\mathbf c^{\mathsf T},\ldots,\mathbf c^{\mathsf T})^{\mathsf T}:\mathbf c\in\mathbb R^2\}.
\end{equation}
Every solution satisfies the discrete length balance
\begin{equation}\label{eq:csf-full-energy}
  L_h^{m+1}
  +\tau^{-1}(\Delta\mathbf x^{m+1})^{\mathsf T}\mathbf M^m\Delta\mathbf x^{m+1}
  +\sum_{i=1}^N\frac{|\mathbf q_i^{m+1}-\mathbf q_i^m|^2+(\ell_i^{m+1}-\ell_i^m)^2}{2\ell_i^m}
  = L_h^m,
\end{equation}
with strict decay $L_h^{m+1}<L_h^m$. Condition
\eqref{eq:translation-kernel} holds automatically for Dziuk~I and~II, is
equivalent to $\operatorname{span}\{\mathbf n_i^m\}_{i=1}^N=\mathbb R^2$
for Schemes~I and~II, and to
$\operatorname{span}\{\mathbf N_i^m\}_{i=1}^N=\mathbb R^2$ for BGN. Both
span conditions hold whenever the signed area $A_h(\mathbf x^m)\ne 0$, in
particular for every simple closed polygon.
\end{theorem}
\begin{proof}
Since $\mathbf K^m\succeq 0$ has kernel $\ker\mathbf K^m=\mathcal T$ and
$\mathbf M^m\succeq 0$, the symmetric matrix
$\mathbf A^m=\mathbf M^m/\tau+\mathbf K^m$ satisfies
$\ker\mathbf A^m=\ker\mathbf M^m\cap\mathcal T$, so $\mathbf A^m$ is
positive definite precisely under \eqref{eq:translation-kernel} (when
$\ker\mathbf A^m\ne\{0\}$, $\mathbf M^m\mathbf x^m/\tau\perp\ker\mathbf A^m$,
so infinitely many solutions exist, differing by translations in
$\ker\mathbf M^m\cap\mathcal T$). The
normal-span criteria follow from Proposition~\ref{prop:metrics}. To verify
the BGN condition when $A_h\ne 0$, recall the signed area
$A_h=-\tfrac12\sum_i\mathbf X_i\cdot\mathbf X_{i+1}^\perp
=\tfrac12\sum_i x_i(y_{i+1}-y_{i-1})$ and its gradient
$w_i\mathbf N_i = \nabla_i A_h = -\tfrac12(\mathbf X_{i+1}-\mathbf X_{i-1})^\perp$.
If a unit vector $\mathbf c\in\mathbb R^2$ is orthogonal to every
$\mathbf N_i$, rotating coordinates so that $\mathbf c=(1,0)^{\mathsf T}$
gives $y_{i+1}-y_{i-1}=2\mathbf c\cdot(w_i\mathbf N_i)=0$ for all $i$,
forcing $A_h=0$. Hence $A_h\ne 0$ implies
$\operatorname{span}\{\mathbf N_i\}=\mathbb R^2$, and therefore also
$\operatorname{span}\{\mathbf n_i\}=\mathbb R^2$ since each $\mathbf N_i$
is a convex combination of $\mathbf n_{i-1}$ and $\mathbf n_i$.

Taking the inner product of \eqref{eq:fulldiscrete} with
$\Delta\mathbf x^{m+1}$ gives
\begin{equation}
  \tau^{-1}(\Delta\mathbf x^{m+1})^{\mathsf T}\mathbf M^m\Delta\mathbf x^{m+1}
  = -\sum_{i=1}^N\frac{\mathbf q_i^{m+1}\cdot(\mathbf q_i^{m+1}-\mathbf q_i^m)}{\ell_i^m}.
\end{equation}
Applying the elementary vector identity (for $\mathbf a\ne 0$)
\begin{equation}\label{eq:length-inequality}
  \frac{\mathbf b\cdot(\mathbf b-\mathbf a)}{|\mathbf a|}
  = |\mathbf b|-|\mathbf a|
    +\frac{|\mathbf b-\mathbf a|^2+(|\mathbf b|-|\mathbf a|)^2}{2|\mathbf a|}
\end{equation}
to each edge proves \eqref{eq:csf-full-energy}. Equality $L_h^{m+1}=L_h^m$
would require $\mathbf q_i^{m+1}=\mathbf q_i^m$ and
$\mathbf M^m\Delta\mathbf x^{m+1}=0$, whence $\mathbf K^m\mathbf x^{m+1}=0$
and all vertices coincide, contradicting $\ell_i^m>0$. Thus $L_h^{m+1}<L_h^m$.
\end{proof}

\begin{remark}[$O(N)$ complexity and edge nondegeneracy]\label{rem:csf-complexity}
Under \eqref{eq:translation-kernel}, the increment system
$\mathbf A^m\Delta\mathbf x^{m+1}=-\nabla L_h(\mathbf x^m)$ has a
symmetric positive definite cyclic block-tridiagonal matrix with
$2\times 2$ blocks. Partitioning off the last vertex yields a standard
block-tridiagonal principal submatrix plus a $2\times 2$ Schur complement,
allowing direct solution via block Cholesky factorization in $O(N)$
operations and storage. Note that Theorem~\ref{thm2} does not automatically
guarantee $\ell_i^{m+1}>0$, so edge nondegeneracy must be verified before
advancing to the next step.
\end{remark}

\section{Extensions to other \texorpdfstring{$L^2$}{L2}-geometric flows}

We now extend the consistent edge-normal metric $\Phi_{2,h}$ to
area-preserving, planar Willmore, and anisotropic flows.

\subsection{Area-preserving curve shortening flow}
The signed polygonal area and its nodal gradient $\mathbf a=\nabla A_h$ are
\begin{equation}\label{eq: apcsf free energy}
  A_h(\mathbf x)=-\frac12\sum_{i=1}^N\mathbf X_i\cdot\mathbf X_{i+1}^\perp,
  \qquad \mathbf a_i(\mathbf x)=-\tfrac12(\mathbf X_{i+1}-\mathbf X_{i-1})^\perp.
\end{equation}
Minimizing the constrained Lagrangian
$\mathcal L_h(\mathbf x;\mathbf u,\lambda)=\Phi_{2,h}(\mathbf x;\mathbf u)
+\nabla L_h(\mathbf x)\cdot\mathbf u+\lambda\mathbf a(\mathbf x)\cdot\mathbf u$
yields the semidiscrete AP-CSF system
\begin{equation}\label{eq: APCSF semidiscrete}
  \mathbf M_2(\mathbf x)\dot{\mathbf x}+\nabla L_h(\mathbf x)+\lambda\mathbf a(\mathbf x)=0,
  \qquad \mathbf a(\mathbf x)\cdot\dot{\mathbf x}=0,
\end{equation}
whose differentiable solutions exactly preserve $A_h(\mathbf x(t))$ and
satisfy $\dot L_h=-2\Phi_{2,h}\leq 0$.

Freezing the geometry in the first equation while enforcing the exact
quadratic area constraint gives the fully discrete AP-CSF step:
\begin{equation}\label{eq:APCSFfulldiscrete APCSF}
  \begin{cases}
    \mathbf M_2^m(\mathbf x^{m+1}-\mathbf x^m)/\tau
      +\mathbf K^m\mathbf x^{m+1}+\lambda^{m+1}\mathbf a(\mathbf x^m)=0,\\[.25em]
    A_h(\mathbf x^{m+1})=A_h(\mathbf x^0).
  \end{cases}
\end{equation}
With $\mathbf A^m=\mathbf M_2^m/\tau+\mathbf K^m$,
$\mathbf b^m=\mathbf M_2^m\mathbf x^m/\tau$, and $\mathbf a^m=\mathbf a(\mathbf x^m)$,
Newton's method for \eqref{eq:APCSFfulldiscrete APCSF} solves at each
iterate $(\mathbf y,\lambda)$ the bordered linear system
\begin{equation}\label{eq: iterapcsf}
  \begin{pmatrix}\mathbf A^m & \mathbf a^m\\
                 \mathbf a(\mathbf y)^{\mathsf T} & 0\end{pmatrix}
  \begin{pmatrix}\delta\mathbf y\\ \delta\lambda\end{pmatrix}
  = -\begin{pmatrix}\mathbf A^m\mathbf y+\lambda\mathbf a^m-\mathbf b^m\\
                    A_h(\mathbf y)-A_h(\mathbf x^0)\end{pmatrix}.
\end{equation}
Because $A_h$ is quadratic,
\begin{equation}\label{eq:area-quadratic-remainder}
  A_h(\mathbf x^{m+1})-A_h(\mathbf x^m)
  = \mathbf a(\mathbf x^m)\cdot\Delta\mathbf x^{m+1}+A_h(\Delta\mathbf x^{m+1}),
\end{equation}
so exact area conservation does not force
$\mathbf a(\mathbf x^m)\cdot\Delta\mathbf x^{m+1}=0$, and the unconditional
length-decay proof of Theorem~\ref{thm2} does not automatically carry over.
Instead, we obtain local existence and small-step energy decay as follows.

\begin{proposition}[Local branch for the frozen-area step]\label{prop:local-area}
Fix a polygon $\mathbf x$ with $\ell_i>0$, assume
$\mathbf M=\mathbf M_2(\mathbf x)$ is positive definite and
$\mathbf a=\nabla A_h(\mathbf x)\ne 0$, and let $W_h$ be $C^2$ near
$\mathbf x$ with a fixed matrix $\mathbf K$ satisfying
$\mathbf K\mathbf x=\nabla W_h(\mathbf x)$. For $\tau>0$, consider
\begin{equation}\label{eq:local-area-step}
  \mathbf M(\mathbf y-\mathbf x)/\tau+\mathbf K\mathbf y+\lambda\mathbf a=0,
  \qquad A_h(\mathbf y)=A_h(\mathbf x).
\end{equation}
For sufficiently small $\tau>0$, \eqref{eq:local-area-step} admits a smooth
branch $\mathbf y(\tau)=\mathbf x+\tau\mathbf u(\tau)$, $\lambda(\tau)$
that is locally unique near $(\mathbf u_0,\lambda_0)$ defined by
\begin{equation}\label{eq:initial-area-multiplier}
  \lambda_0 = -\frac{\mathbf a^{\mathsf T}\mathbf M^{-1}\nabla W_h(\mathbf x)}
                    {\mathbf a^{\mathsf T}\mathbf M^{-1}\mathbf a},
  \qquad
  \mathbf u_0 = -\mathbf M^{-1}\bigl(\nabla W_h(\mathbf x)+\lambda_0\mathbf a\bigr).
\end{equation}
On this branch, edge lengths remain positive, and if $\mathbf u_0\ne 0$
then $W_h(\mathbf y(\tau))<W_h(\mathbf x)$ for sufficiently small $\tau>0$
(if $\mathbf u_0=0$, the local branch is stationary).
\end{proposition}
\begin{proof}
Using \eqref{eq:area-quadratic-remainder} and $\mathbf y=\mathbf x+\tau\mathbf u$,
rewrite \eqref{eq:local-area-step} as
$\mathbf M\mathbf u+\nabla W_h(\mathbf x)+\tau\mathbf K\mathbf u+\lambda\mathbf a=0$
and $\mathbf a^{\mathsf T}\mathbf u+\tau A_h(\mathbf u)=0$. At $\tau=0$,
the Jacobian in $(\mathbf u,\lambda)$ is the saddle-point matrix
$\bigl(\begin{smallmatrix}\mathbf M & \mathbf a\\ \mathbf a^{\mathsf T} & 0\end{smallmatrix}\bigr)$,
which is invertible since $\mathbf M\succ 0$ and $\mathbf a\ne 0$, with
unique solution $(\mathbf u_0,\lambda_0)$ given by
\eqref{eq:initial-area-multiplier}. By the implicit function theorem, a
smooth local branch $(\mathbf u(\tau),\lambda(\tau))=(\mathbf u_0,\lambda_0)+O(\tau)$
exists for small $\tau>0$. Since $\mathbf a^{\mathsf T}\mathbf u_0=0$ and
$\nabla W_h(\mathbf x)=-\mathbf M\mathbf u_0-\lambda_0\mathbf a$, Taylor
expansion gives
\begin{equation}
  W_h(\mathbf y(\tau))-W_h(\mathbf x)
  = \tau\nabla W_h(\mathbf x)^{\mathsf T}\mathbf u_0+O(\tau^2)
  = -\tau\mathbf u_0^{\mathsf T}\mathbf M\mathbf u_0+O(\tau^2),
\end{equation}
which is strictly negative for small $\tau>0$ whenever $\mathbf u_0\ne 0$.
If $\mathbf u_0=0$, then $\nabla W_h(\mathbf x)+\lambda_0\mathbf a=0$, so
$(\mathbf y,\lambda)=(\mathbf x,\lambda_0)$ solves
\eqref{eq:local-area-step} for every $\tau>0$ and therefore coincides with
the locally unique branch.
\end{proof}

Crucially, under \eqref{eq:translation-kernel} the nonlinear system
\eqref{eq:APCSFfulldiscrete APCSF} can be solved \emph{directly in $O(N)$
operations without Newton iteration}. Factoring the cyclic
block-tridiagonal matrix $\mathbf A^m$ once and solving two right-hand
sides,
\begin{equation}\label{eq:area-schur-rhs}
  \mathbf A^m\boldsymbol\delta_0 = -\nabla L_h(\mathbf x^m),
  \qquad \mathbf A^m\mathbf v = \mathbf a^m,
\end{equation}
gives $\mathbf x^{m+1}=\mathbf p-\lambda^{m+1}\mathbf v$ with
$\mathbf p=\mathbf x^m+\boldsymbol\delta_0$. Substituting into
$A_h(\mathbf x^{m+1})=A_h(\mathbf x^0)$ yields the exact scalar quadratic
equation for $\lambda=\lambda^{m+1}$:
\begin{equation}\label{eq:area-multiplier-quadratic}
  a_2\lambda^2 - b_1\lambda + c_0 = 0,
\end{equation}
where $a_2 = A_h(\mathbf v)$, $b_1 = \mathbf a(\mathbf p)^{\mathsf T}\mathbf v$,
and $c_0 = A_h(\mathbf p)-A_h(\mathbf x^0)$ (evaluated in increment form
via \eqref{eq:area-quadratic-remainder} to avoid floating-point
cancellation). Under the hypotheses of Proposition~\ref{prop:local-area}
with $A_h(\mathbf x^m)=A_h(\mathbf x^0)$,
$(\mathbf A^m)^{-1}=\tau(\mathbf M_2^m+\tau\mathbf K^m)^{-1}$ gives
$a_2=O(\tau^2)$, $b_1=\tau(\mathbf a^m)^{\mathsf T}(\mathbf M_2^m)^{-1}\mathbf a^m+O(\tau^2)>0$,
and $c_0=-\tau(\mathbf a^m)^{\mathsf T}(\mathbf M_2^m)^{-1}\nabla L_h(\mathbf x^m)+O(\tau^2)$.
Hence $b_1^2-4a_2c_0>0$ for small $\tau>0$, and the root continuous from
$\lambda_0$ is
\begin{equation}\label{eq:bounded-area-root}
  \lambda_{\mathrm{loc}}
  = \frac{2c_0}{b_1+\sqrt{b_1^2-4a_2c_0}}
  = \lambda_0 + O(\tau),
\end{equation}
which remains valid even when $a_2=0$ (reducing to $c_0/b_1$); whenever
$a_2\ne 0$, the spurious second root
$(b_1+\sqrt{b_1^2-4a_2c_0})/(2a_2)$ grows in magnitude at least as fast as
$\tau^{-1}$ as $\tau\downarrow 0$. The same direct
$O(N)$ reduction applies verbatim to anisotropic area-preserving steps in
Section~4.3.

\subsection{Planar Willmore flow}
For planar Willmore flow, we pair $\Phi_{2,h}$ with the one-sided polygonal
bending energy
\begin{equation}\label{eq:discrete-bending}
  W_{\mathrm b,h}(\mathbf x)
  = \sum_{i=1}^N\frac{1-\mathbf t_i\cdot\mathbf t_{i-1}}{\ell_i},
  \qquad \mathbf t_i = \mathbf q_i/\ell_i.
\end{equation}
Because the centered vertex turning angle $\varphi_i$ is divided by the
asymmetric length $\ell_i$, consistency of \eqref{eq:discrete-bending}
requires local edge-ratio uniformity $\ell_i/\ell_{i-1}\to 1$: as verified
in Appendix~\ref{app:bending}, even a quasi-uniform alternating mesh on the
unit circle with gap ratio $\eta\ne 1$ converges to
$\pi(1+\eta)^2/(4\eta)\ne\pi$. Replacing $\ell_i$ by the symmetric dual
edge length $\bar\ell_i=(\ell_{i-1}+\ell_i)/2$ gives
\begin{equation}\label{eq:discrete-bending-sym}
  W_{\mathrm b,h}^{\mathrm{sym}}(\mathbf x)
  = \sum_{i=1}^N\frac{1-\mathbf t_i\cdot\mathbf t_{i-1}}{\bar\ell_i},
\end{equation}
which agrees with \eqref{eq:discrete-bending} on uniform meshes and
restores energy consistency on general ordered refinements
(Appendix~\ref{app:bending}). We analyze the one-sided discretization
\eqref{eq:discrete-bending} below to expose its stability limitations.

Differentiating \eqref{eq:discrete-bending} via edge vectors
(Appendix~\ref{app:bending}) yields the five-point gradient
\begin{equation}\label{eq:bending-gradient}
  \nabla_i W_{\mathrm b,h}
  = \alpha_{i-2}\mathbf X_{i-2}+\beta_{i-1}\mathbf X_{i-1}
   +\zeta_i\mathbf X_i+\beta_i\mathbf X_{i+1}+\alpha_i\mathbf X_{i+2},
\end{equation}
where, periodically in $i$,
\begin{align}
  \alpha_i &= \frac{1}{\ell_{i+1}^2\ell_i},\qquad
  \zeta_i = -\alpha_i-\beta_i-\beta_{i-1}-\alpha_{i-2},\nonumber\\
  \beta_i &= -\frac{1}{\ell_{i+1}^2\ell_i}
             -\frac{\mathbf q_{i+1}\cdot\mathbf q_i}{\ell_{i+1}^2\ell_i^3}
             +\frac{1}{\ell_i^3}-\frac{1}{\ell_i^2\ell_{i-1}}
             -\frac{2\mathbf q_i\cdot\mathbf q_{i-1}}{\ell_i^4\ell_{i-1}}.
\end{align}
Writing $\nabla W_{\mathrm b,h}(\mathbf x)=\mathbf B(\mathbf x)\mathbf x$
with the symmetric cyclic block-pentadiagonal matrix $\mathbf B(\mathbf x)$
(summing wrapped indices if $N\le 4$), the semidiscrete Onsager system
$\mathbf M_2(\mathbf x)\dot{\mathbf x}+\nabla W_{\mathrm b,h}(\mathbf x)=0$
satisfies $\dot W_{\mathrm b,h}=-2\Phi_{2,h}\leq 0$. Freezing the geometric
coefficients yields the linear cyclic block-pentadiagonal step
\begin{equation}\label{eq: WF fulldiscrete}
  \mathbf M_2^m\frac{\mathbf x^{m+1}-\mathbf x^m}{\tau}
  +\mathbf B(\mathbf x^m)\mathbf x^{m+1} = 0.
\end{equation}
Unlike CSF, this linearization is not unconditionally energy-stable:
homogeneity of degree $-1$ gives
\begin{equation}\label{eq:bending-negative-direction}
  \mathbf x^{\mathsf T}\mathbf B(\mathbf x)\mathbf x
  = \mathbf x^{\mathsf T}\nabla W_{\mathrm b,h}(\mathbf x)
  = -W_{\mathrm b,h}(\mathbf x) < 0,
\end{equation}
so $\mathbf B(\mathbf x)$ always has negative eigenvalues and
$\mathbf M_2^m/\tau+\mathbf B(\mathbf x^m)$ becomes singular or indefinite
at sufficiently large $\tau$. The following result makes this behavior
explicit on a regular polygon.

\begin{proposition}[Singular steps on a regular polygon]\label{prop:radial-wf}
Let $\mathbf x=r\mathbf e$ be a regular $N$-gon with $r>0$, $N\geq 4$,
$\alpha=\pi/N$, and unit radial blocks
$\mathbf E_i=(\cos(2\pi\rho_i),\sin(2\pi\rho_i))^{\mathsf T}$. Define
\begin{equation}
  \tau_{\mathrm t} = \tfrac23 r^4\sin^2\alpha,
  \qquad
  \tau_* = 2r^4\cos^2\alpha.
\end{equation}
Then $\tau_{\mathrm t}<\tau_*$, and for the frozen Willmore step
\eqref{eq: WF fulldiscrete} with $\tau>0$:
\begin{enumerate}
  \item[(i)] At $\tau=\tau_{\mathrm t}$, the coefficient matrix
  $\mathbf M_2/\tau+\mathbf B$ is singular with tangential nullvector
  $\mathbf e_{\mathrm t}=(\mathbf E_1^{\perp\mathsf T},\ldots,\mathbf E_N^{\perp\mathsf T})^{\mathsf T}$
  and \eqref{eq: WF fulldiscrete} admits infinitely many solutions; for
  every $\tau>\tau_{\mathrm t}$, the matrix is indefinite.
  \item[(ii)] At $\tau=\tau_*$, the system \eqref{eq: WF fulldiscrete} has
  no solution.
  \item[(iii)] For every $\tau\ne\tau_*$, \eqref{eq: WF fulldiscrete}
  admits the radial solution $\mathbf x^+=r_+\mathbf e$ with signed scale
  \begin{equation}\label{eq:wf-radial-step}
    r_+ = \frac{r}{1-\tau/\tau_*},
  \end{equation}
  whose bending energy exceeds $W_{\mathrm b,h}(\mathbf x)$ if and only if
  $\tau>2\tau_*$.
\end{enumerate}
\end{proposition}
\begin{proof}
Set $\ell=2r\sin\alpha$ and $c=\cos(2\alpha)$. On each edge, the endpoint
normal projections of $\mathbf e$ are $(\cos\alpha,\cos\alpha)$ and those
of $\mathbf e_{\mathrm t}$ are $(\sin\alpha,-\sin\alpha)$, so assembly of
$\mathbf M_2$ yields
\begin{equation}
  \mathbf M_2\mathbf e = \ell\cos^2\alpha\,\mathbf e,
  \qquad
  \mathbf M_2\mathbf e_{\mathrm t} = \tfrac13\ell\sin^2\alpha\,\mathbf e_{\mathrm t}.
\end{equation}
In \eqref{eq:bending-gradient}, $\alpha_i=\ell^{-3}$,
$\beta_i=-(1+3c)\ell^{-3}$, and $\zeta_i=6c\ell^{-3}$. Using
$\mathbf E_{i+k}+\mathbf E_{i-k}=2\cos(2k\alpha)\mathbf E_i$ (and the same
for $\mathbf E_i^\perp$), both $\mathbf e$ and $\mathbf e_{\mathrm t}$ are
eigenvectors of $\mathbf B$ with eigenvalue
$b = -2(1-c)^2/\ell^3 = -\sin\alpha/r^3$. Thus
$(\mathbf M_2/\tau+\mathbf B)\mathbf e = \frac{\sin\alpha}{r^3}(\tau_*/\tau-1)\mathbf e$
and
$(\mathbf M_2/\tau+\mathbf B)\mathbf e_{\mathrm t} = \frac{\sin\alpha}{r^3}(\tau_{\mathrm t}/\tau-1)\mathbf e_{\mathrm t}$.
Since $N\ge 4$ implies $\tan^2\alpha\le 1<3$, we have $\tau_{\mathrm t}<\tau_*$.
The radial balance gives \eqref{eq:wf-radial-step} for all $\tau\ne\tau_*$;
at $\tau=\tau_{\mathrm t}$, adding any multiple of $\mathbf e_{\mathrm t}$
yields infinitely many solutions. For $\tau>\tau_{\mathrm t}$,
$\mathbf e_{\mathrm t}^{\mathsf T}(\mathbf M_2/\tau+\mathbf B)\mathbf e_{\mathrm t}<0$,
whereas any nonzero translation $\mathbf w\in\mathcal T$ satisfies
$\mathbf B\mathbf w=0$ and $\mathbf w^{\mathsf T}\mathbf M_2\mathbf w>0$,
so $\mathbf M_2/\tau+\mathbf B$ is indefinite. At $\tau=\tau_*$,
$\mathbf e\in\ker(\mathbf M_2/\tau_*+\mathbf B)$ while
$\mathbf e^{\mathsf T}(\mathbf M_2 r\mathbf e/\tau_*)>0$, so symmetry
implies incompatibility. Finally, since $W_{\mathrm b,h}(r\mathbf e)=N\sin\alpha/r$
and the new polygon has radius $|r_+|$, the energy ratio is $|1-\tau/\tau_*|$,
which exceeds $1$ precisely when $\tau>2\tau_*$.
\end{proof}

At fixed $r$, the tangential singular step shrinks as
$\tau_{\mathrm t}\sim 2\pi^2r^4/(3N^2)$ while the radial pole approaches
$\tau_*\to 2r^4$.

\subsection{Anisotropic flows}
Let $\gamma\in C^1_{\mathrm{per}}(\mathbb R)$ be strictly positive. The
discrete anisotropic energy is
\begin{equation}\label{eq: aniapcsf free energy}
  W_{\gamma,h}(\mathbf x) = \sum_{i=1}^N \gamma(\theta_i)\ell_i,
\end{equation}
extended continuously by $0$ for any collapsed edge $\ell_i=0$. Here
$\theta_i$ is defined modulo $2\pi$ by
$\mathbf n_i=(\sin\theta_i,\cos\theta_i)^{\mathsf T}$. Because
$\nabla_{\mathbf q_i}\theta_i = -\mathbf q_i^\perp/\ell_i^2$ at a nonzero
edge, differentiation yields
\begin{equation}\label{eq:anisotropic-gradient}
  \nabla_i W_{\gamma,h} = -\mathbf H_i+\mathbf H_{i-1},
  \qquad
  \mathbf H_i = \gamma(\theta_i)\frac{\mathbf q_i}{\ell_i}
               -\gamma'(\theta_i)\frac{\mathbf q_i^\perp}{\ell_i}.
\end{equation}
Using $\Phi_{2,h}$, the semidiscrete ani-CSF system reads
\begin{equation}\label{eq: aniCSF semidiscrete}
  \mathbf f_i(\dot{\mathbf X}_i,\dot{\mathbf X}_{i+1})
  +\mathbf f_{i-1}(\dot{\mathbf X}_i,\dot{\mathbf X}_{i-1})
  = 6(\mathbf H_i-\mathbf H_{i-1}),
  \qquad i=1,\ldots,N.
\end{equation}
Freezing the edge length and orientation coefficients gives the linear
fully discrete ani-CSF step:
\begin{equation}\label{eq: aniCSF full-discrete}
  \mathbf f_i^m(\mathbf U_i^{m+1},\mathbf U_{i+1}^{m+1})
  +\mathbf f_{i-1}^m(\mathbf U_i^{m+1},\mathbf U_{i-1}^{m+1})
  = 6\bigl(\mathbf H_i^{m+1;m}-\mathbf H_{i-1}^{m+1;m}\bigr),
\end{equation}
where
\begin{equation}\label{eq:anisotropic-frozen-flux}
  \mathbf H_i^{m+1;m} = \frac{1}{\ell_i^m}\bigl[\gamma(\theta_i^m)\mathbf q_i^{m+1}
                        -\gamma'(\theta_i^m)(\mathbf q_i^{m+1})^\perp\bigr].
\end{equation}
Let $\mathbf K_\gamma^m$ denote the cyclic block-tridiagonal matrix whose
action replaces $\mathbf q_i^{m+1}$ by $\mathbf Y_{i+1}-\mathbf Y_i$ in
$-\mathbf H_i^{m+1;m}+\mathbf H_{i-1}^{m+1;m}$, so that
\eqref{eq: aniCSF full-discrete} reads
$\mathbf M_2^m\Delta\mathbf x^{m+1}/\tau+\mathbf K_\gamma^m\mathbf x^{m+1}=0$.
Because of the $\gamma'(\theta_i^m)$ skew terms, $\mathbf K_\gamma^m$ is
generally nonsymmetric, yet its cyclic block-tridiagonal structure still
permits an $O(N)$ direct solve. Imposing the exact area constraint gives
the ani-APCSF step
\begin{equation}\label{eq:ani-area-step}
  \begin{cases}
    \mathbf M_2^m(\mathbf x^{m+1}-\mathbf x^m)/\tau
      +\mathbf K_\gamma^m\mathbf x^{m+1}+\lambda^{m+1}\mathbf a(\mathbf x^m)=0,\\[.25em]
    A_h(\mathbf x^{m+1})=A_h(\mathbf x^0),
  \end{cases}
\end{equation}
which admits the same $O(N)$ scalar-quadratic reduction
\eqref{eq:area-schur-rhs}--\eqref{eq:bounded-area-root} (with
$\mathbf K_\gamma^m$ and $\nabla W_{\gamma,h}(\mathbf x^m)$, under
\eqref{eq:translation-kernel} and $\gamma>0$) and satisfies
Proposition~\ref{prop:local-area} whenever $\gamma\in C^2_{\mathrm{per}}$,
$\mathbf M_2^m\succ 0$, $\mathbf a(\mathbf x^m)\ne 0$, and
$A_h(\mathbf x^m)=A_h(\mathbf x^0)$.

\begin{theorem}[Semidiscrete anisotropic energy dissipation]\label{thm3}
For $\gamma\in C^1_{\mathrm{per}}(\mathbb R)$, any differentiable solution
$\mathbf x(t)$ with $\ell_i(t)>0$ of \eqref{eq: aniCSF semidiscrete}---or
of its area-constrained counterpart
$\mathbf M_2\dot{\mathbf x}+\nabla W_{\gamma,h}+\lambda\mathbf a=0$,
$\mathbf a\cdot\dot{\mathbf x}=0$---satisfies
\begin{equation}
  \frac{\mathrm dW_{\gamma,h}}{\mathrm{d}t}
  = -\dot{\mathbf x}^{\mathsf T}\mathbf M_2(\mathbf x)\dot{\mathbf x}
  = -2\Phi_{2,h} \leq 0.
\end{equation}
\end{theorem}
\begin{proof}
Take the inner product of the stationarity equation with $\dot{\mathbf x}$
and apply the chain rule; in the constrained case $\mathbf a\cdot\dot{\mathbf x}=0$
eliminates the multiplier.
\end{proof}

\begin{theorem}[One-step anisotropic solvability and energy estimate]\label{thm4}
Let $m\geq 0$, $\tau>0$, $\ell_i^m>0$, and suppose
$\gamma\in C^1_{\mathrm{per}}(\mathbb R)$ is strictly positive. Under
\eqref{eq:translation-kernel} for $\mathbf M_2^m$, the step
\eqref{eq: aniCSF full-discrete} has a unique solution. If, moreover,
\begin{equation}\label{eq:anisotropic-condition}
  D(\theta,\phi) := 2\gamma(\theta)-\gamma(\theta)\cos(\theta-\phi)
                    -\gamma'(\theta)\sin(\theta-\phi)-\gamma(\phi) \geq 0
  \qquad \forall\,\theta,\phi\in\mathbb R,
\end{equation}
then
\begin{equation}
  W_{\gamma,h}^{m+1}
  +\tau^{-1}(\Delta\mathbf x^{m+1})^{\mathsf T}\mathbf M_2^m\Delta\mathbf x^{m+1}
  \leq W_{\gamma,h}^m.
\end{equation}
\end{theorem}
\begin{proof}
Periodic summation by parts and $\mathbf v\cdot\mathbf v^\perp=0$ give
\begin{equation}
  \mathbf y^{\mathsf T}\mathbf K_\gamma^m\mathbf y
  = \sum_{i=1}^N\frac{\gamma(\theta_i^m)}{\ell_i^m}|\mathbf Y_{i+1}-\mathbf Y_i|^2 \geq 0.
\end{equation}
Hence $\mathbf y\in\ker(\mathbf M_2^m/\tau+\mathbf K_\gamma^m)$ implies
$\mathbf y\in\ker\mathbf M_2^m\cap\mathcal T=\{0\}$, so the square system
is invertible even when $\mathbf K_\gamma^m$ is nonsymmetric.

Next, taking the inner product of
$\mathbf M_2^m\Delta\mathbf x^{m+1}/\tau+\mathbf K_\gamma^m\mathbf x^{m+1}=0$
with $\Delta\mathbf x^{m+1}$ gives
\begin{equation}
  \tau^{-1}(\Delta\mathbf x^{m+1})^{\mathsf T}\mathbf M_2^m\Delta\mathbf x^{m+1}
  = -\sum_{i=1}^N\mathbf H_i^{m+1;m}\cdot(\mathbf q_i^{m+1}-\mathbf q_i^m).
\end{equation}
Fix an edge and write $a=\ell_i^m>0$, $b=\ell_i^{m+1}$, and
$\theta=\theta_i^m$. If $b=0$, the new flux and energy vanish and
$a\gamma(\theta)>0$ gives the bound trivially. Otherwise set
$\phi=\theta_i^{m+1}$; direct expansion in our angle convention gives the
edge identity~\cite[Eqs.~(4.19)--(4.21)]{Li2021}
\begin{equation}
  \mathbf H_i^{m+1;m}\cdot(\mathbf q_i^{m+1}-\mathbf q_i^m)
  -\bigl[b\gamma(\phi)-a\gamma(\theta)\bigr]
  = \frac{\gamma(\theta)}{a}(b-a)^2 + bD(\theta,\phi) \geq 0.
\end{equation}
Summing over $i=1,\ldots,N$ proves the energy estimate.
\end{proof}

\begin{remark}
For $\gamma\in C^2_{\mathrm{per}}$, expanding
$D(\theta,\theta+s)=\tfrac12[\gamma(\theta)-\gamma''(\theta)]s^2+o(s^2)$
shows that \eqref{eq:anisotropic-condition} requires
$\gamma-\gamma''\ge 0$. For $\gamma(\theta)=1+\beta\cos(k\theta)$
(integer $k\geq 2$), the condition holds if and only if
$|\beta|\le 1/(k^2+1)$~\cite[Corollary~4.4]{Li2021}, which is stricter than
the weak-anisotropy threshold $|\beta|<1/(k^2-1)$. Strongly anisotropic
flows ($\beta>1/(k^2-1)$) lose forward parabolicity in the unregularized
continuum PDE and are therefore presented below only as qualitative
polygonal demonstrations.
\end{remark}

\section{Numerical results}

We test the accuracy, discrete energy dissipation, area conservation, and
mesh-quality behavior of the Onsager discretizations across circular,
elliptical, and nonconvex curves. Linear CSF and anisotropic steps are
solved in $O(N)$ operations (Remark~\ref{rem:csf-complexity}). For the
area-preserving schemes, we advance via the exact scalar-quadratic
reduction \eqref{eq:area-schur-rhs}--\eqref{eq:bounded-area-root} (using
the bounded root $\lambda_{\mathrm{loc}}$) and also report Newton iteration
counts for \eqref{eq: iterapcsf} with absolute area tolerance $10^{-12}$.

Because tangential motion changes vertex correspondence, we measure shape
errors using whole-curve geometric distances~\cite{bao2017,Bao2021}: the
Hausdorff distance~\cite{scharf2003}
\begin{equation}\label{haus_dist}
  \begin{aligned}
    H(\Gamma_1,\Gamma_2)
    &= \max\bigl\{H_{\to}(\Gamma_1,\Gamma_2),\,H_{\to}(\Gamma_2,\Gamma_1)\bigr\},\\
    H_{\to}(\Gamma_1,\Gamma_2)
    &= \max_{\mathbf p\in\Gamma_1}\min_{\mathbf q\in\Gamma_2}|\mathbf p-\mathbf q|,
  \end{aligned}
\end{equation}
and the manifold distance~\cite{zhao2021} between the enclosed domains
$\Omega_1$ and $\Omega_2$:
\begin{equation}\label{mani_dist}
  M(\Gamma_1,\Gamma_2)
  := \bigl|(\Omega_1\setminus\Omega_2)\cup(\Omega_2\setminus\Omega_1)\bigr|
  = |\Omega_1|+|\Omega_2|-2|\Omega_1\cap\Omega_2|.
\end{equation}
We also monitor the relative discrete energy $W_h^m/W_h^0$ (labeled
$W(t)/W(0)$ in figures), signed relative area change
$\Delta A(t_m)=[A_h(\mathbf x^m)-A_h(\mathbf x^0)]/A_h(\mathbf x^0)$, and
mesh ratio $\Psi(t_m)=\max_i\ell_i^m/\min_i\ell_i^m$.

\subsection{Curve shortening flow}
For CSF starting from the unit circle, the exact solution is the shrinking
circle of radius $R(t)=\sqrt{1-2t}$ ($0\leq t<\tfrac12$)~\cite{2011Lecture}.
We measure the errors
$e_{h,\tau}^{\mathrm Q}(t_m):=\mathrm Q(\Gamma_h^m,\Gamma(t_m))$
($\mathrm Q\in\{\mathrm H,\mathrm M\}$, $h=1/N$, $\tau=10^{-6}$) using the
exact regular-polygon formulas in Appendix~\ref{app:circles}, and compute
spatial convergence orders via
$\operatorname{Order}^{\mathrm Q}
=\log_2\bigl(e_{h,\tau}^{\mathrm Q}(t_m)/e_{h/2,\tau}^{\mathrm Q}(t_m)\bigr)$.

Table~\ref{tab:CSF} reports the errors at $t=0.25$, confirming
approximately second-order spatial convergence for all five schemes in both
distances. Consistent with Remark~\ref{rem:metric-comparison} and
Appendix~\ref{app:circles}, BGN, Scheme~I, and Scheme~II share the same
regular-polygon recurrence and produce identical entries, while Dziuk~I
yields smaller errors on the circle because its radial factor $a_N=1$ has
no radial mass-lumping bias.

\begin{table}[htbp]
\centering
\caption{Whole-curve numerical errors and spatial convergence rates for CSF from a unit circle at $t=0.25$ with $\tau=10^{-6}$. BGN, Scheme~I, and Scheme~II coincide identically on the regular-polygon branch.}
\label{tab:CSF}
\small
\begin{tabular}{lrrrr}
\toprule
\multicolumn{5}{c}{Manifold distance}\\
\midrule
 & $N=16$ & $N=32$ & $N=64$ & $N=128$\\
\midrule
Dziuk scheme I & 4.006e-02 & 1.007e-02 & 2.519e-03 & 6.275e-04\\
Order & -- & 1.99 & 2.00 & 2.01\\
Dziuk scheme II & 7.991e-02 & 2.013e-02 & 5.040e-03 & 1.258e-03\\
Order & -- & 1.99 & 2.00 & 2.00\\
BGN / Schemes I, II & 1.006e-01 & 2.521e-02 & 6.304e-03 & 1.574e-03\\
Order & -- & 2.00 & 2.00 & 2.00\\
\midrule
\multicolumn{5}{c}{Hausdorff distance}\\
\midrule
 & $N=16$ & $N=32$ & $N=64$ & $N=128$\\
\midrule
Dziuk scheme I & 1.359e-02 & 3.404e-03 & 8.510e-04 & 2.122e-04\\
Order & -- & 2.00 & 2.00 & 2.00\\
Dziuk scheme II & 2.267e-02 & 5.676e-03 & 1.419e-03 & 3.542e-04\\
Order & -- & 2.00 & 2.00 & 2.00\\
BGN / Schemes I, II & 2.744e-02 & 6.826e-03 & 1.704e-03 & 4.253e-04\\
Order & -- & 2.01 & 2.00 & 2.00\\
\bottomrule
\end{tabular}
\end{table}

\begin{figure}[htbp]
  \centering
  \includegraphics[width=0.96\linewidth]{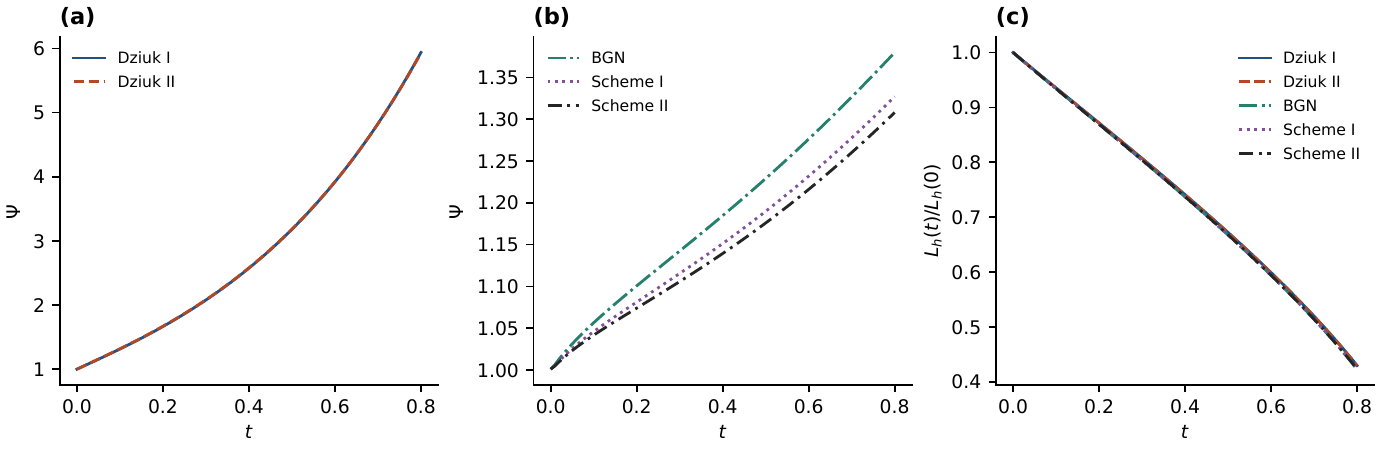}
  \caption{Evolution of geometric quantities under CSF for the ellipse \eqref{eq: ell initial} ($N=128$, $\tau=1/100$) using Dziuk schemes I and II \eqref{eq:fullPFEMDziuk} and \eqref{eq:NMLdzuik fulldiscrete}, the BGN scheme \eqref{eq: fullBGN PFEM}, Scheme~I \eqref{eq:our fulldiscrete scheme}, and Scheme~II \eqref{eq:Xu fulldiscrete}: (a) mesh ratio of the Dziuk schemes; (b) mesh ratio of the normal-metric schemes; (c) representative relative length histories.}
  \label{fig: csf mesh ell}
\end{figure}

We next compare all five schemes on the ellipse
\begin{equation}\label{eq: ell initial}
  \mathbf X(\rho,0) = (2\cos(2\pi\rho),\sin(2\pi\rho))^{\mathsf T},
  \qquad \rho\in[0,1],
\end{equation}
sampled at equal smooth-arclength intervals ($N=128$, $\tau=1/100$). In
agreement with Remark~\ref{rem:metric-comparison}, Fig.~\ref{fig: csf mesh ell}
shows strong mesh distortion under the full-velocity Dziuk~I and~II schemes
(terminal mesh ratios $5.937$ and $5.928$ at $t=0.8$), whereas BGN,
Scheme~I, and Scheme~II maintain well-distributed vertices ($1.380$,
$1.327$, and $1.308$, respectively). All five length histories decrease
monotonically as guaranteed by Theorem~\ref{thm2}.

\begin{figure}[htbp]
  \centering
  \includegraphics[width=0.96\linewidth]{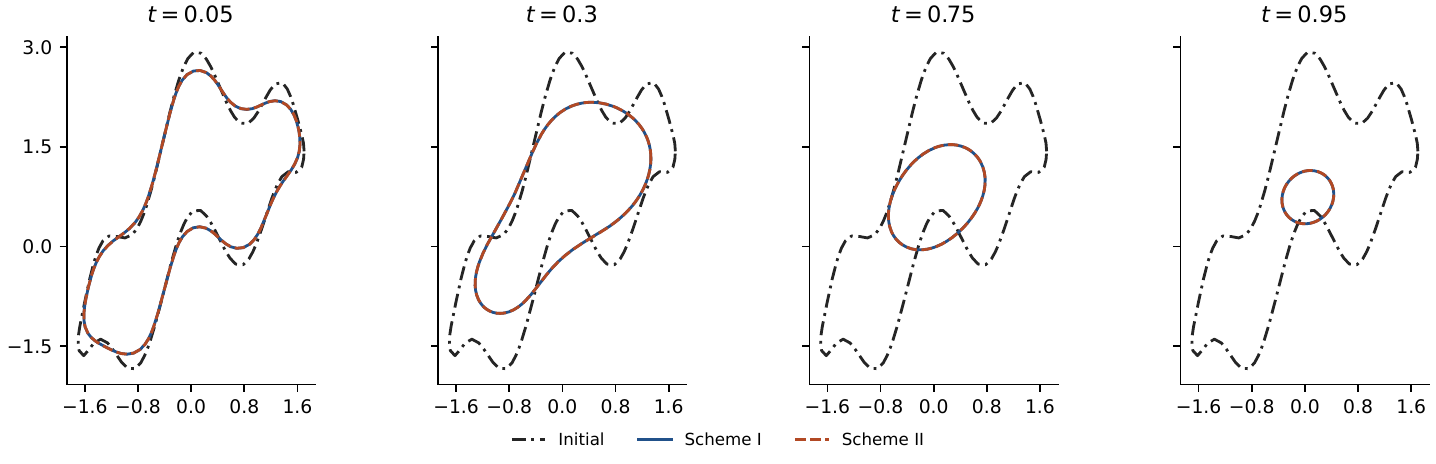}
  \caption{Evolution of a nonconvex curve under CSF computed by Scheme~I \eqref{eq:our fulldiscrete scheme} and Scheme~II \eqref{eq:Xu fulldiscrete} with $N=128$ and $\tau=1/100$ at $t=0.05,0.3,0.75,0.95$.}
  \label{fig: csf evo mikula}
\end{figure}

To test a strongly nonconvex geometry, we evolve
\begin{equation}
  \begin{split}
    x(\rho,0) &= 1.7\cos(2\pi\rho),\\
    y(\rho,0) &= 1.7\bigl[0.5\sin(2\pi\rho)+\sin(\cos(2\pi\rho))\\
              &\qquad+\sin(2\pi\rho)\bigl(0.2+\sin(2\pi\rho)\sin^2(6\pi\rho)\bigr)\bigr].
  \end{split}
\end{equation}
Figure~\ref{fig: csf evo mikula} shows that both edge-normal schemes
smoothly resolve the concave indentations and evolve the curve toward
increasingly circular shrinking profiles, qualitatively consistent with
smooth CSF~\cite{2011Lecture}.

\subsection{Area-preserving curve shortening flow}
To test spatial convergence of the area-conserving scheme
\eqref{eq:APCSFfulldiscrete APCSF} on the ellipse \eqref{eq: ell initial},
we sample each initial $N$-gon ($N=16,32,64,128$) at angles $2\pi i/N$ and
rescale uniformly by $\sqrt{2\pi/A_h(\mathbf x^0)}$ so that all meshes
share the exact enclosed area $A_0=2\pi$ (eliminating the geometric lower
bound $M(\Gamma_1,\Gamma_2)\ge ||\Omega_1|-|\Omega_2||$). Errors at
$t=0.1,1.0,2.5$ ($\tau=10^{-4}$) are evaluated against a resolved reference
solution computed with $N_{\mathrm{ref}}=1024$ and $\tau_{\mathrm{ref}}=10^{-4}$
(whose $512$-to-$1024$ refinement change is below $6.47\times 10^{-5}$ in
$M$ and $2.35\times 10^{-5}$ in $H$). Table~\ref{tab:apcsf_ell} shows
approximately second-order convergence in both distances (with rates
$1.84$--$2.04$). At $t=2.5$, as the ellipse approaches the equal-area circle
of radius $\sqrt{2}$, the manifold errors match the equal-area
regular-polygon approximation ($6.26\times 10^{-2}$ at $N=16$ down to
$9.71\times 10^{-4}$ at $N=128$).

\begin{table}[htbp]
\centering
\caption{Whole-curve numerical errors and spatial convergence rates for AP-CSF \eqref{eq:APCSFfulldiscrete APCSF} at $t=0.1,1.0,2.5$ ($\tau=10^{-4}$, area-normalized initial ellipse $A_0=2\pi$, reference $N_{\mathrm{ref}}=1024$).}
\label{tab:apcsf_ell}
\small
\renewcommand{\arraystretch}{1.10}
\begin{tabular}{lrrrr}
\toprule
\multicolumn{5}{c}{Manifold distance}\\
\midrule
 & $N=16$ & $N=32$ & $N=64$ & $N=128$\\
\midrule
$e_{h,\tau}^{\mathrm M}(0.1)$ & 6.661e-02 & 1.651e-02 & 4.073e-03 & 9.949e-04\\
Order & -- & 2.01 & 2.02 & 2.03\\
$e_{h,\tau}^{\mathrm M}(1.0)$ & 6.713e-02 & 1.668e-02 & 4.172e-03 & 1.046e-03\\
Order & -- & 2.01 & 2.00 & 2.00\\
$e_{h,\tau}^{\mathrm M}(2.5)$ & 6.300e-02 & 1.566e-02 & 3.911e-03 & 9.808e-04\\
Order & -- & 2.01 & 2.00 & 2.00\\
\midrule
\multicolumn{5}{c}{Hausdorff distance}\\
\midrule
 & $N=16$ & $N=32$ & $N=64$ & $N=128$\\
\midrule
$e_{h,\tau}^{\mathrm H}(0.1)$ & 1.996e-02 & 5.169e-03 & 1.268e-03 & 3.100e-04\\
Order & -- & 1.95 & 2.03 & 2.03\\
$e_{h,\tau}^{\mathrm H}(1.0)$ & 2.045e-02 & 4.980e-03 & 1.278e-03 & 3.574e-04\\
Order & -- & 2.04 & 1.96 & 1.84\\
$e_{h,\tau}^{\mathrm H}(2.5)$ & 1.938e-02 & 4.803e-03 & 1.200e-03 & 2.992e-04\\
Order & -- & 2.01 & 2.00 & 2.00\\
\bottomrule
\end{tabular}
\end{table}

\begin{figure}[htbp]
  \centering
  \includegraphics[width=0.94\linewidth]{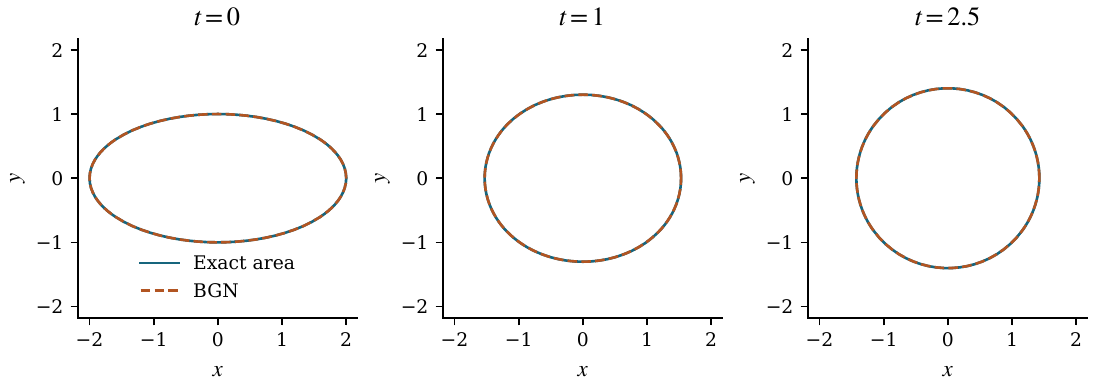}
  \caption{Ellipse profiles under AP-CSF computed by the area-conserving scheme \eqref{eq:APCSFfulldiscrete APCSF} and the BGN scheme \eqref{eq: BGN APCSF WF full} at (a) $t=0$, (b) $t=1$, and (c) $t=2.5$.}
  \label{fig: apcsf evo ell}
\end{figure}

\begin{figure}[htbp]
  \centering
  \includegraphics[width=0.92\linewidth]{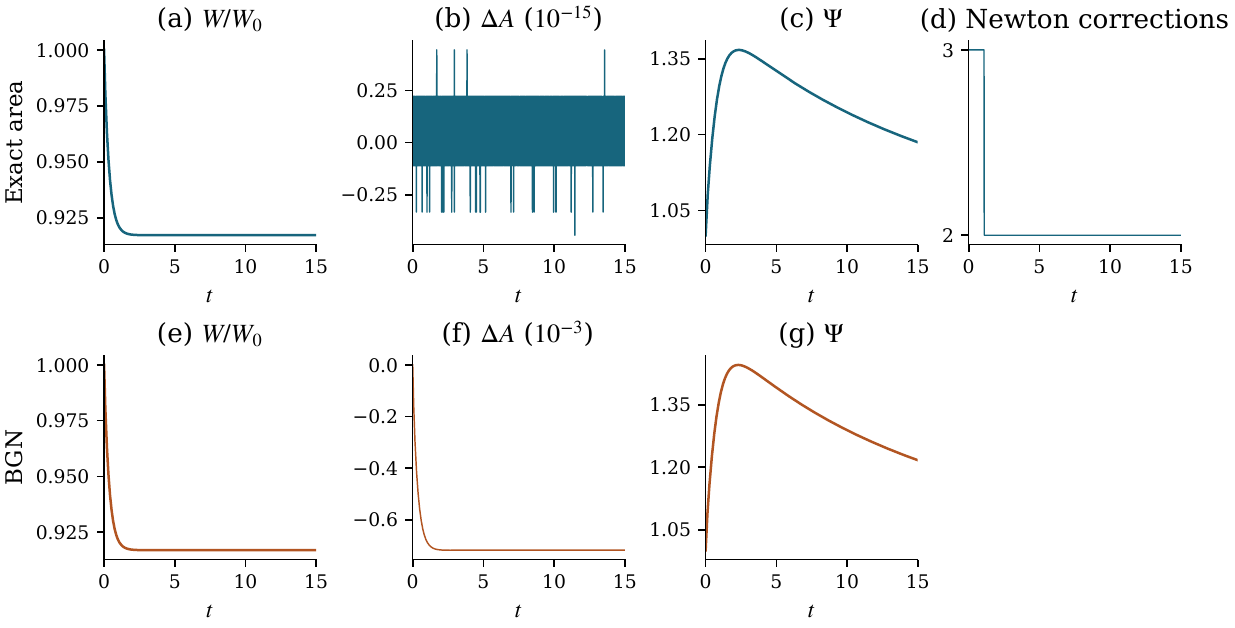}
  \caption{Geometric diagnostics under AP-CSF for the ellipse \eqref{eq: ell initial} ($N=128$, $\tau=1/100$): (a)--(d) relative energy $W(t)/W(0)$, signed relative area change $\Delta A(t)$, mesh ratio $\Psi(t)$, and Newton iteration count of \eqref{eq:APCSFfulldiscrete APCSF}; (e)--(g) relative energy, signed relative area change, and mesh ratio of BGN \eqref{eq: BGN APCSF WF full}.}
  \label{fig: apcsf geo ell}
\end{figure}

Figures~\ref{fig: apcsf evo ell} and~\ref{fig: apcsf geo ell} compare
\eqref{eq:APCSFfulldiscrete APCSF} against the linearized-area BGN scheme
\eqref{eq: BGN APCSF WF full} on the equal-arclength ellipse ($N=128$,
$\tau=1/100$). Both schemes exhibit monotone length decay, reaching
relative lengths $0.917175$ (exact-area step) and $0.916846$ (BGN) and mesh
ratios $1.185$ and $1.217$ at $t=15$. However, the exact-area scheme
maintains $|\Delta A|<5\times 10^{-16}$, whereas the linearized BGN step
incurs an area drift of $\Delta A=-7.17\times 10^{-4}$ (at $\tau=10^{-3}$,
the exact-area step further reduces the terminal mesh ratio to $1.0002$).

\begin{figure}[htbp]
  \centering
  \includegraphics[width=0.94\linewidth]{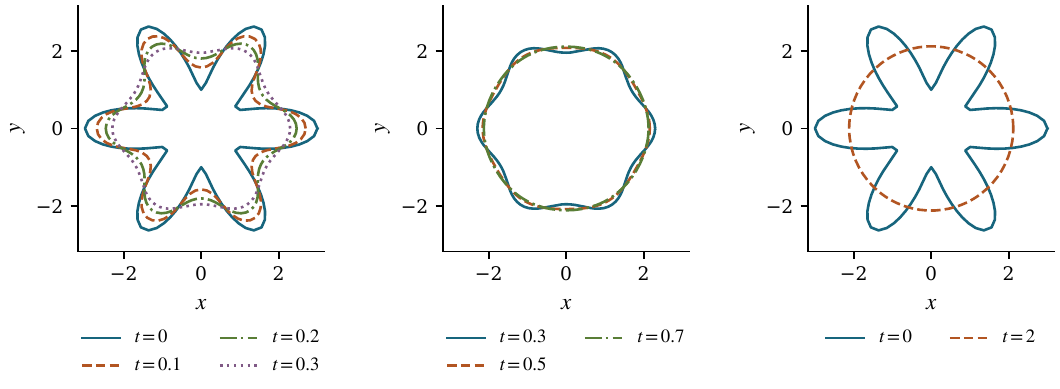}
  \caption{Evolution of the flower-shaped curve under AP-CSF computed by \eqref{eq:APCSFfulldiscrete APCSF} with $N=128$ and $\tau=1/100$: (a) $t\in[0,0.3]$; (b) $t\in[0.3,0.7]$; (c) near-equilibrium profile at $t=2$.}
  \label{fig: apcsf evo flower}
\end{figure}

\begin{figure}[htbp]
  \centering
  \includegraphics[width=0.92\linewidth]{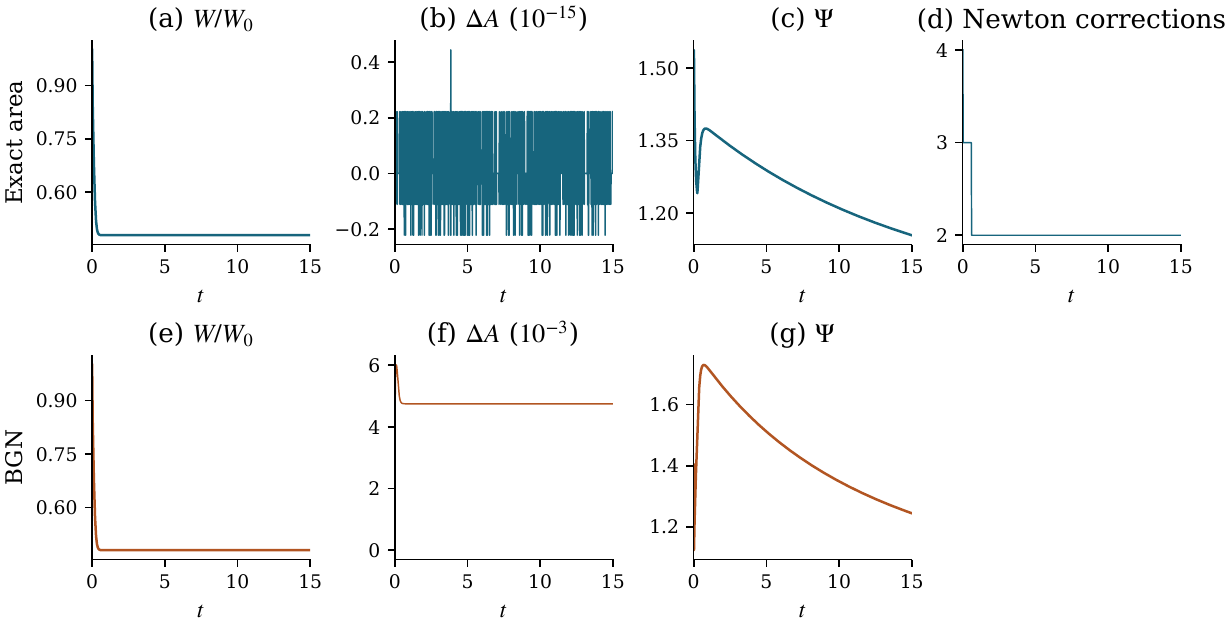}
  \caption{Geometric diagnostics under AP-CSF for the flower-shaped curve ($N=128$, $\tau=1/100$): (a)--(d) relative energy, signed relative area change, mesh ratio, and Newton iteration count of \eqref{eq:APCSFfulldiscrete APCSF}; (e)--(g) relative energy, signed relative area change, and mesh ratio of BGN \eqref{eq: BGN APCSF WF full}.}
  \label{fig: apcsf geo flower}
\end{figure}

We also test \eqref{eq:APCSFfulldiscrete APCSF} on the six-petal nonconvex
flower curve
\begin{equation}
  \mathbf X(\rho,0) = (2+\cos(12\pi\rho))
                      (\cos(2\pi\rho),\sin(2\pi\rho))^{\mathsf T},
  \qquad \rho\in[0,1].
\end{equation}
As shown in Figs.~\ref{fig: apcsf evo flower} and~\ref{fig: apcsf geo flower},
the flower relaxes cleanly toward the equal-area circle (reducing the
manifold distance from $7.96$ initially to $6.47\times 10^{-3}$ at $t=2$).
At $t=15$, the mesh ratios are $1.154$ (exact-area step) and $1.244$ (BGN);
the exact-area scheme keeps $|\Delta A|<5\times 10^{-16}$, while BGN peaks
at $\Delta A=6.01\times 10^{-3}$ and ends at $4.75\times 10^{-3}$.

\subsection{Planar Willmore flow}
Starting from the unit circle, smooth planar Willmore flow expands with
radius $R(t)=(1+2t)^{1/4}$ ($t\geq 0$). Table~\ref{tab:will} reports
whole-curve errors for the frozen-coefficient Willmore step
\eqref{eq: WF fulldiscrete} ($\tau=10^{-5}$, evaluated via
\eqref{eq:wf-radial-step} and Appendix~\ref{app:circles}), showing
second-order spatial convergence in both distances.

\begin{table}[htbp]
\centering
\caption{Whole-curve errors and spatial convergence rates for planar Willmore flow \eqref{eq: WF fulldiscrete} from a unit circle with $\tau=10^{-5}$.}
\label{tab:will}
\small
\begin{tabular}{lrrrr}
\toprule
\multicolumn{5}{c}{Manifold distance}\\
\midrule
 & $N=16$ & $N=32$ & $N=64$ & $N=128$\\
\midrule
$t=0.1$ & 7.721e-02 & 1.942e-02 & 4.861e-03 & 1.213e-03\\
Order & -- & 1.99 & 2.00 & 2.00\\
$t=2.5$ & 1.019e-01 & 2.550e-02 & 6.371e-03 & 1.587e-03\\
Order & -- & 2.00 & 2.00 & 2.01\\
$t=10$ & 1.751e-01 & 4.372e-02 & 1.092e-02 & 2.726e-03\\
Order & -- & 2.00 & 2.00 & 2.00\\
\midrule
\multicolumn{5}{c}{Hausdorff distance}\\
\midrule
 & $N=16$ & $N=32$ & $N=64$ & $N=128$\\
\midrule
$t=0.1$ & 1.842e-02 & 4.619e-03 & 1.155e-03 & 2.885e-04\\
Order & -- & 2.00 & 2.00 & 2.00\\
$t=2.5$ & 1.757e-02 & 4.397e-03 & 1.098e-03 & 2.735e-04\\
Order & -- & 2.00 & 2.00 & 2.01\\
$t=10$ & 2.163e-02 & 5.404e-03 & 1.350e-03 & 3.368e-04\\
Order & -- & 2.00 & 2.00 & 2.00\\
\bottomrule
\end{tabular}
\end{table}

\begin{figure}[htbp]
  \centering
  \includegraphics[width=0.95\linewidth]{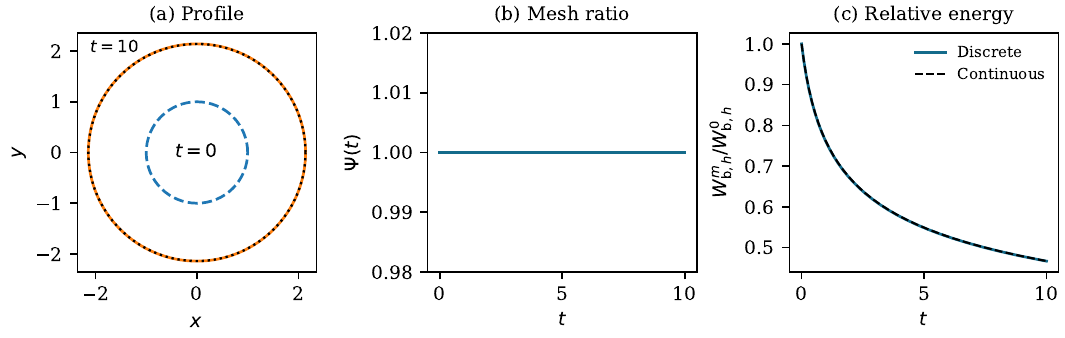}
  \caption{Regular-polygon Willmore evolution \eqref{eq: WF fulldiscrete} with $N=128$ and $\tau=10^{-2}$: (a) initial profile (dashed), computed profile at $t=10$ (solid), and exact circle (dotted); (b) mesh ratio; (c) relative bending energy.}
  \label{fig: WF allplot cir}
\end{figure}

\begin{figure}[htbp]
  \centering
  \includegraphics[width=0.95\linewidth]{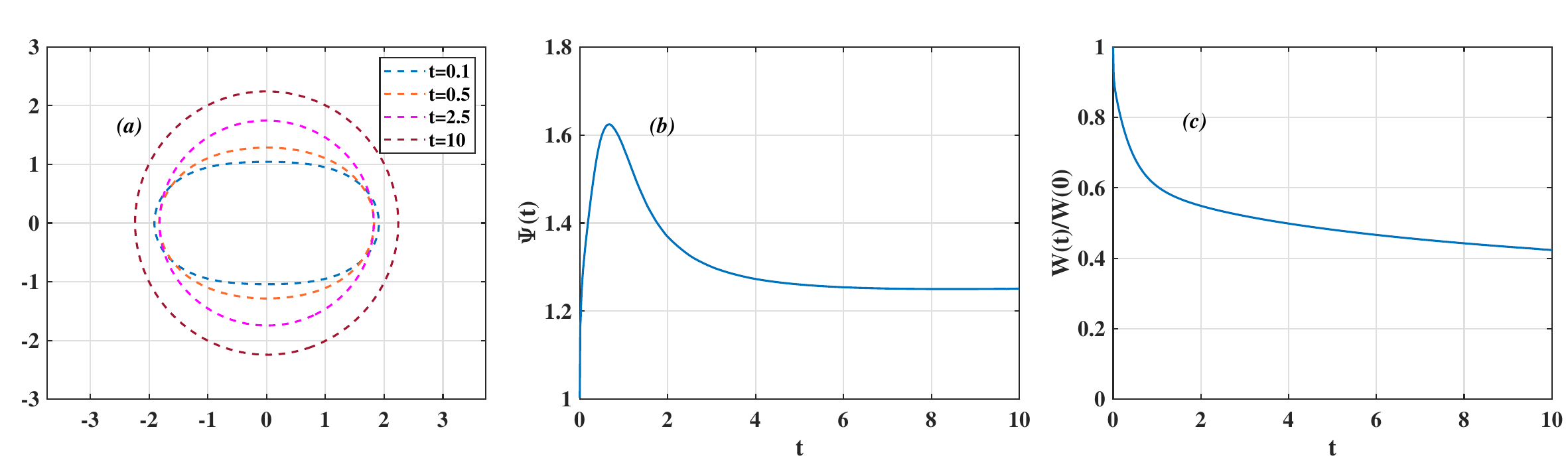}
  \caption{Ellipse evolution under planar Willmore flow \eqref{eq: WF fulldiscrete} with $N=128$ and $\tau=1/100$: (a) curve profiles at $t=0.1,0.5,2.5,10$; (b) mesh ratio; (c) relative bending energy.}
  \label{fig: WF allplot ell}
\end{figure}

Figure~\ref{fig: WF allplot cir} displays the regular-polygon evolution
with $N=128$ and $\tau=10^{-2}$, where symmetry preserves $\Psi(t)=1$ and
the energy ratio $1/r_h^m$ closely tracks $(1+2t)^{-1/4}$ even though
$\tau=10^{-2}$ exceeds $\tau_{\mathrm t}\simeq 4.02\times 10^{-4}$ while
lying below the radial pole $\tau_*\simeq 1.999$. For the equal-arclength
ellipse \eqref{eq: ell initial} ($N=128$, $\tau=1/100$),
Fig.~\ref{fig: WF allplot ell} shows monotone decay of the bending energy
to $W_h^{1000}/W_h^0=0.42335$ and a terminal mesh ratio $\Psi(10)=1.250$
($1.158$ when $\tau$ is halved). As established in
Proposition~\ref{prop:radial-wf} and Appendix~\ref{app:bending}, however,
these runs do not guarantee unconditional stability or general-mesh
consistency for the frozen one-sided bending discretization.

\subsection{Anisotropic flows}
We consider two standard classes of anisotropic surface energy
densities~\cite{bao2017,Li2021}:
\begin{itemize}
  \item \emph{Case 1 ($k$-fold anisotropy):}
  $\gamma(\theta)=1+\beta\cos(k\theta)$ with $0<\beta<1$ and
  $k\in\{2,3,4,6\}$, which is strongly anisotropic for
  $\beta>1/(k^2-1)$ and satisfies Theorem~\ref{thm4} for
  $|\beta|\le 1/(k^2+1)$.
  \item \emph{Case 2 (Riemannian-like metric anisotropy):}
  $\gamma(\theta)=\sqrt{\mathbf n(\theta)^{\mathsf T}\mathbf G_1\mathbf n(\theta)}$
  with $\mathbf G_1=\operatorname{diag}(1,2)$, which satisfies
  $\lambda_{\max}(\mathbf G_1)\le 2\lambda_{\min}(\mathbf G_1)$ and hence
  \eqref{eq:anisotropic-condition}~\cite[Corollary~4.3]{Li2021}.
\end{itemize}

\begin{figure}[htbp]
  \centering
  \includegraphics[width=0.90\linewidth]{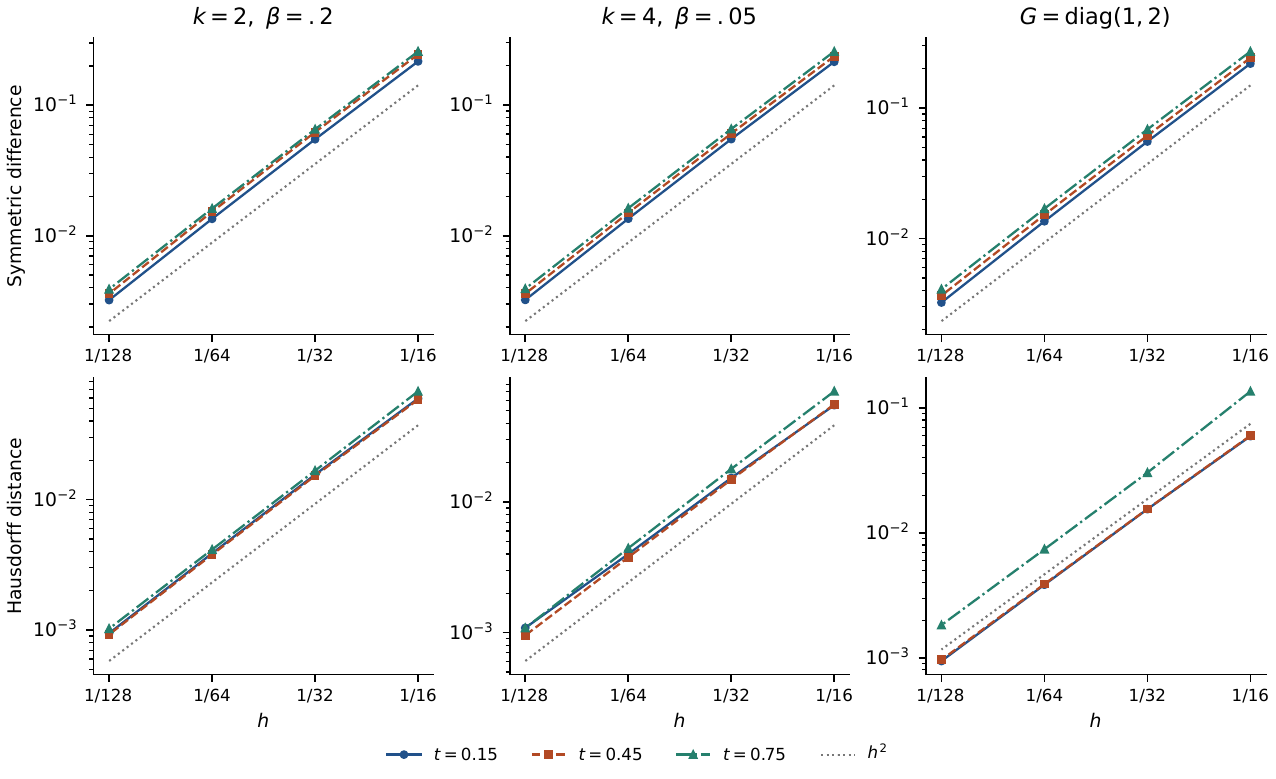}
  \caption{Log--log plots of spatial errors for ani-CSF \eqref{eq: aniCSF full-discrete} from the ellipse \eqref{eq: ell initial} at $t=0.15,0.45,0.75$ under three weakly anisotropic densities: $k=2,\beta=0.2$ (left); $k=4,\beta=0.05$ (middle); $\mathbf G_1=\operatorname{diag}(1,2)$ (right). Top row: manifold distance $e_{h,\tau}^{\mathrm M}$; bottom row: Hausdorff distance $e_{h,\tau}^{\mathrm H}$, plotted against $h=1/N$.}
  \label{fig: anicsf error ell}
\end{figure}

\begin{figure}[htbp]
  \centering
  \includegraphics[width=0.84\linewidth]{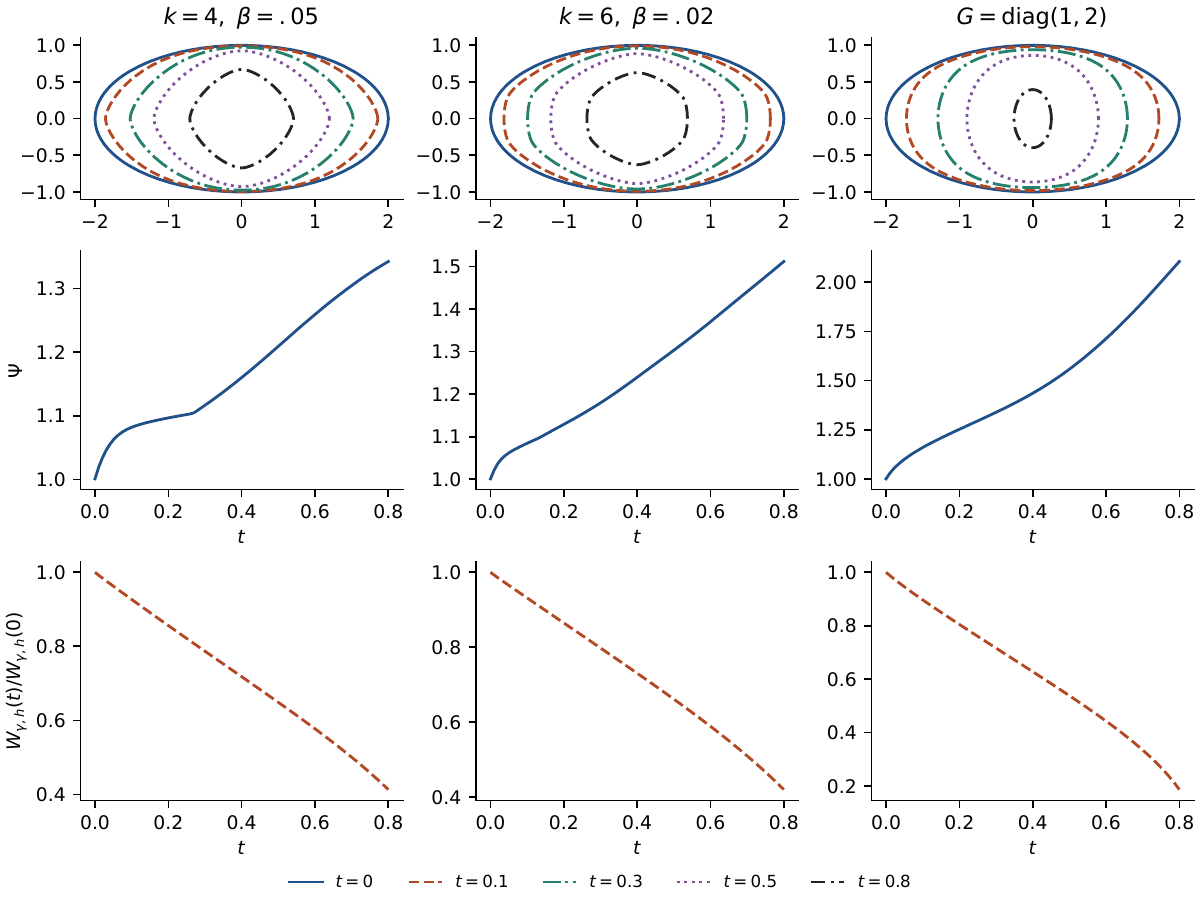}
  \caption{Evolution of the ellipse \eqref{eq: ell initial} and geometric diagnostics under ani-CSF \eqref{eq: aniCSF full-discrete} ($N=128$, $\tau=1/100$) for three weakly anisotropic densities: $k=4,\beta=0.05$ (left); $k=6,\beta=0.02$ (middle); $\mathbf G_1=\operatorname{diag}(1,2)$ (right).}
  \label{fig: anicsf geo ell}
\end{figure}

\begin{figure}[htbp]
  \centering
  \includegraphics[width=0.90\linewidth]{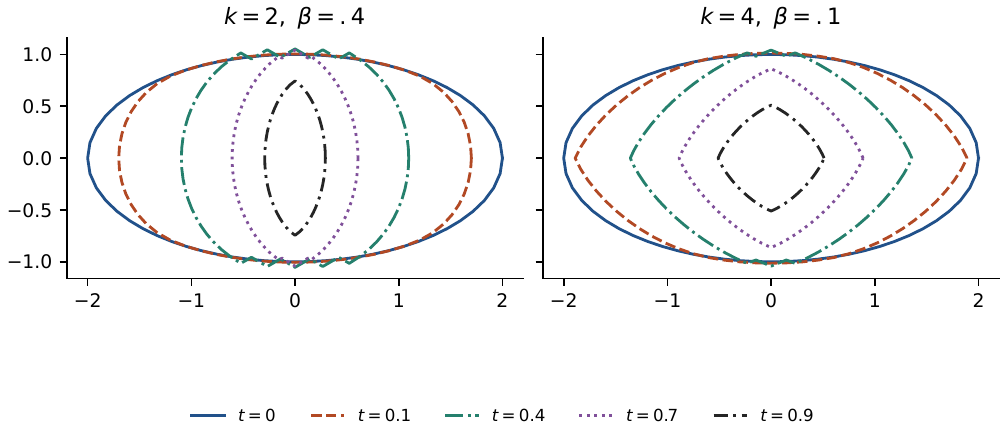}
  \caption{Strongly anisotropic curve evolution under ani-CSF \eqref{eq: aniCSF full-discrete} ($N=64$, $\tau=10^{-3}$): (a) $\gamma(\theta)=1+0.4\cos(2\theta)$; (b) $\gamma(\theta)=1+0.1\cos(4\theta)$.}
  \label{fig: anicsf evo strong}
\end{figure}

Figure~\ref{fig: anicsf error ell} shows spatial convergence of ani-CSF
\eqref{eq: aniCSF full-discrete} from the equal-arclength ellipse
\eqref{eq: ell initial} ($\tau=10^{-4}$, reference $N=1024$) for three
weakly anisotropic densities satisfying Theorem~\ref{thm4}. Across
$t=0.15,0.45,0.75$, the observed orders range from $1.85$ to $2.16$ in both
distances. Figure~\ref{fig: anicsf geo ell} compares the evolution, mesh
ratio, and energy dissipation ($N=128$, $\tau=1/100$) under three weakly
anisotropic densities ($k=4,\beta=0.05$; $k=6,\beta=0.02$; and
$\mathbf G_1=\operatorname{diag}(1,2)$): discrete energy decays
monotonically in accordance with Theorem~\ref{thm4}, with terminal mesh
ratios $1.342$, $1.512$, and $2.105$ at $t=0.8$.
Figure~\ref{fig: anicsf evo strong} illustrates qualitative faceted
polygonal profiles under strongly anisotropic densities ($k=2,\beta=0.4$
and $k=4,\beta=0.1$, $N=64$, $\tau=10^{-3}$), where the unregularized
continuum PDE loses forward parabolicity and strong edge shortening occurs
on fixed meshes.

\begin{figure}[htbp]
  \centering
  \includegraphics[width=0.84\linewidth]{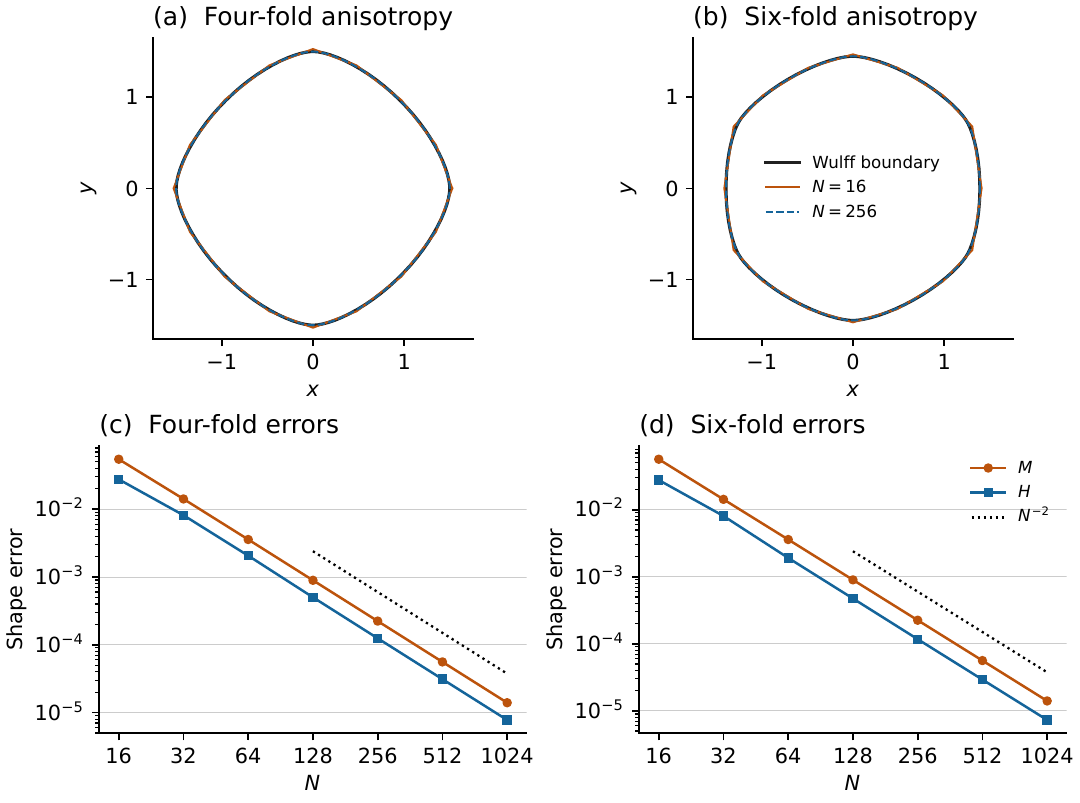}
  \caption{Stationary polygons of area $2\pi$ for the four- and six-fold densities. Top row: comparison with the analytical Wulff shape. Bottom row: whole-curve errors from $N=16$ to $1024$ with an $N^{-2}$ reference slope.}
  \label{fig: aniapcsf equi ell}
\end{figure}

For $\gamma\in C^2_{\mathrm{per}}$ with $\gamma>0$ and
$\gamma+\gamma''>0$, the unit Wulff body $\mathcal W_\gamma$ has boundary
$\partial\mathcal W_\gamma$ parametrized by $\mathbf X_\gamma(\theta)$ and
area $|\mathcal W_\gamma|=\tfrac12\int_0^{2\pi}[\gamma(\theta)^2-\gamma'(\theta)^2]\,\mathrm d\theta$,
and the constrained equilibrium minimizer of area $A_0>0$ centered at
$\mathbf c\in\mathbb R^2$ is the area-scaled Wulff
shape~\cite{andrews2001,bao2017}
\begin{equation}\label{eq:wulff-smooth}
  \Gamma_{\gamma,A_0,\mathbf c}
  = \mathbf c + \sqrt{A_0/|\mathcal W_\gamma|}\,\partial\mathcal W_\gamma,
  \qquad
  \mathbf X_\gamma(\theta) = \gamma(\theta)\mathbf n(\theta)-\gamma'(\theta)\mathbf t(\theta),
\end{equation}
where $\mathbf t(\theta)=(-\cos\theta,\sin\theta)^{\mathsf T}$ (giving
$|\mathcal W_\gamma|=\pi[1-(k^2-1)\beta^2/2]$ for the smooth $k$-fold case
and $|\mathcal W_\gamma|=\pi\sqrt{\det\mathbf G_1}$ for Case~2). Table~\ref{tab:aniapcsf_ell}
reports equilibrium errors of ani-APCSF \eqref{eq:ani-area-step} from the
area-normalized ellipse ($A_0=2\pi$) against $\Gamma_{\gamma,2\pi,\mathbf 0}$,
integrated until nodal speeds and stationary forces fall below $10^{-12}$
(with $|\Delta A|<6\times 10^{-16}$ throughout). All four weakly
anisotropic cases exhibit second-order equilibrium convergence ($2.00$ in
$M$ and $2.00$--$2.04$ in $H$ on the finest meshes), further confirmed up
to $N=1024$ for stationary four- and six-fold polygons in
Fig.~\ref{fig: aniapcsf equi ell}.

\begin{table}[htbp]
\centering
\caption{Whole-curve equilibrium errors and spatial convergence rates for ani-APCSF \eqref{eq:ani-area-step} against the exact area-scaled Wulff shape $\Gamma_{\gamma,2\pi,\mathbf 0}$ \eqref{eq:wulff-smooth}, initialized from the area-normalized ellipse ($A_0=2\pi$).}
\label{tab:aniapcsf_ell}
\small
\begin{tabular}{lrrrr}
\toprule
\multicolumn{5}{c}{Manifold distance}\\
\midrule
 & $N=16$ & $N=32$ & $N=64$ & $N=128$\\
\midrule
2-fold ($\beta=0.2$) & 6.232e-02 & 1.552e-02 & 3.873e-03 & 9.680e-04\\
Order & -- & 2.01 & 2.00 & 2.00\\
4-fold ($\beta=0.05$) & 5.461e-02 & 1.416e-02 & 3.573e-03 & 8.937e-04\\
Order & -- & 1.95 & 1.99 & 2.00\\
6-fold ($\beta=0.02$) & 5.665e-02 & 1.427e-02 & 3.591e-03 & 8.983e-04\\
Order & -- & 1.99 & 1.99 & 2.00\\
Riemannian ($\mathbf G_1=\operatorname{diag}(1,2)$) & 6.264e-02 & 1.557e-02 & 3.887e-03 & 9.713e-04\\
Order & -- & 2.01 & 2.00 & 2.00\\
\midrule
\multicolumn{5}{c}{Hausdorff distance}\\
\midrule
 & $N=16$ & $N=32$ & $N=64$ & $N=128$\\
\midrule
2-fold ($\beta=0.2$) & 2.629e-02 & 6.401e-03 & 1.587e-03 & 3.959e-04\\
Order & -- & 2.04 & 2.01 & 2.00\\
4-fold ($\beta=0.05$) & 2.757e-02 & 8.148e-03 & 2.061e-03 & 5.017e-04\\
Order & -- & 1.76 & 1.98 & 2.04\\
6-fold ($\beta=0.02$) & 2.770e-02 & 8.060e-03 & 1.909e-03 & 4.735e-04\\
Order & -- & 1.78 & 2.08 & 2.01\\
Riemannian ($\mathbf G_1=\operatorname{diag}(1,2)$) & 2.187e-02 & 5.419e-03 & 1.352e-03 & 3.378e-04\\
Order & -- & 2.01 & 2.00 & 2.00\\
\bottomrule
\end{tabular}
\end{table}

\begin{figure}[htbp]
  \centering
  \includegraphics[width=0.88\linewidth]{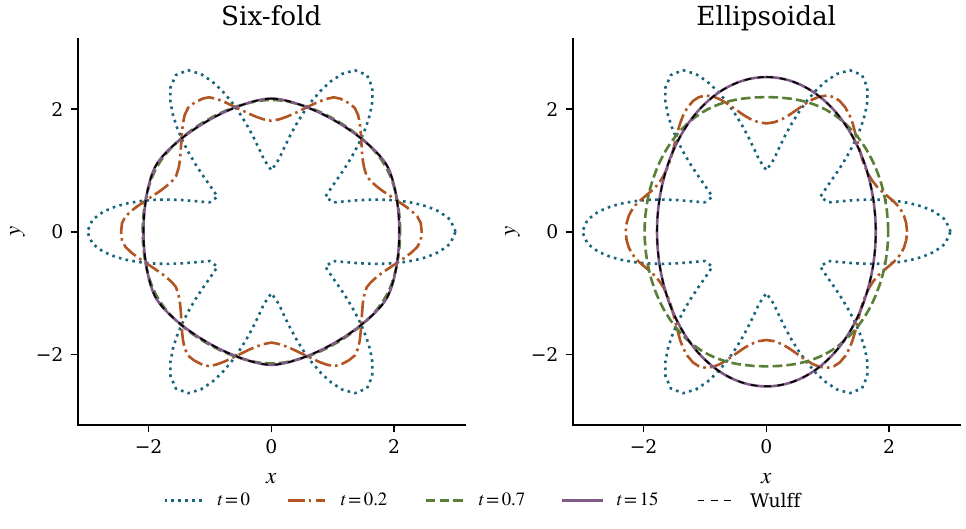}
  \caption{Evolution of the equal-arclength flower polygon at $t=0,0.2,0.7,15$ ($N=128$, $\tau=1/100$) under ani-APCSF for $k=6,\beta=0.02$ (left) and $\mathbf G_1=\operatorname{diag}(1,2)$ (right), with equal-area Wulff references.}
  \label{fig: aniapcsf evo flower}
\end{figure}

\begin{figure}[htbp]
  \centering
  \includegraphics[width=0.92\linewidth]{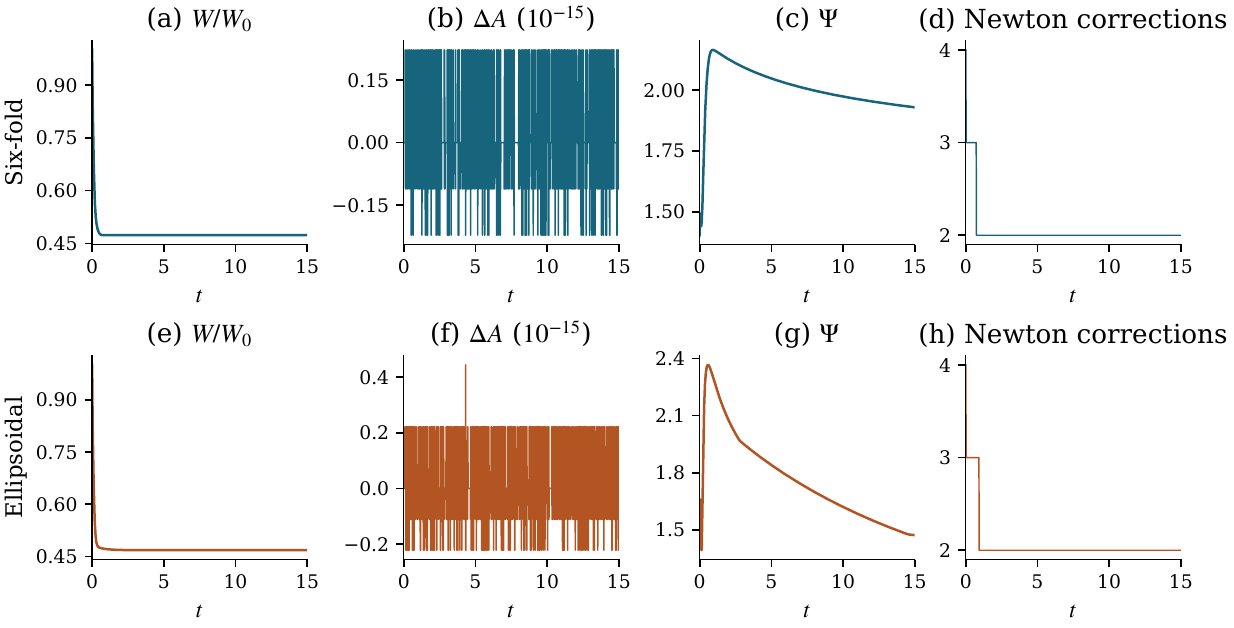}
  \caption{Geometric diagnostics under ani-APCSF \eqref{eq:ani-area-step} for the flower-shaped curve ($N=128$, $\tau=1/100$). Top row: $k=6,\beta=0.02$; bottom row: $\mathbf G_1=\operatorname{diag}(1,2)$. Left to right: relative energy, signed relative area change, mesh ratio, and Newton iteration count.}
  \label{fig: aniapcsf geo flower}
\end{figure}

\begin{figure}[htbp]
  \centering
  \includegraphics[width=0.90\linewidth]{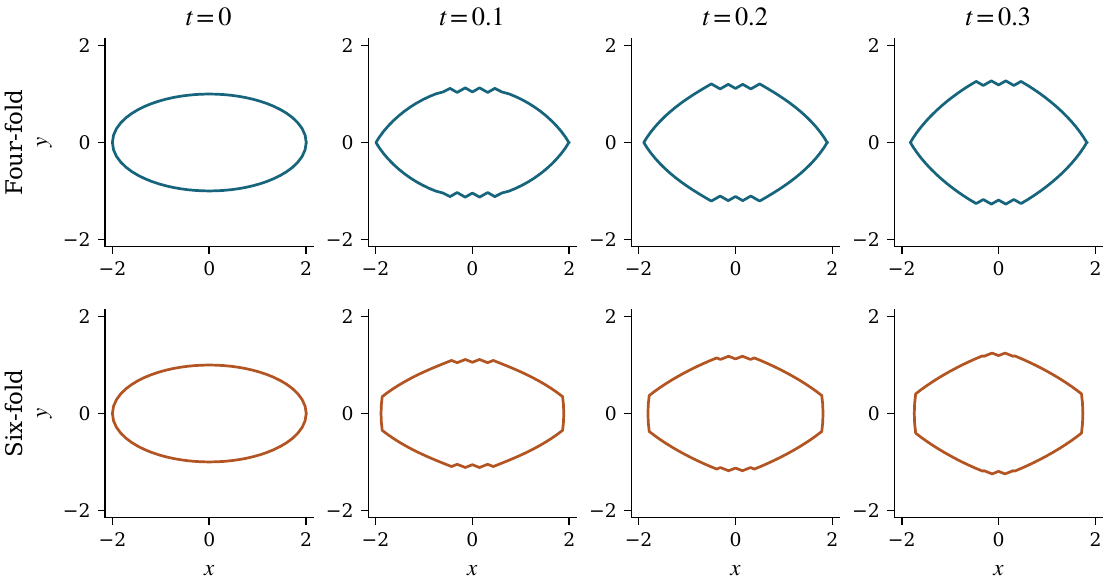}
  \caption{Short-time strongly anisotropic area-preserving evolution of the ellipse ($N=64$, $\tau=10^{-3}$) for $(k,\beta)=(4,0.15)$ (top) and $(6,0.08)$ (bottom) at $t=0,0.1,0.2,0.3$.}
  \label{fig: aniapcsf evo strong}
\end{figure}

Finally, Figs.~\ref{fig: aniapcsf evo flower} and~\ref{fig: aniapcsf geo flower}
show the evolution of the six-petal flower under ani-APCSF ($N=128$,
$\tau=1/100$) for $k=6,\beta=0.02$ and $\mathbf G_1=\operatorname{diag}(1,2)$.
Both runs exhibit monotone energy decay, $|\Delta A|<5\times 10^{-16}$,
terminal manifold errors $2.08\times 10^{-3}$ and $2.47\times 10^{-3}$
against the equal-area Wulff shapes at $t=15$, and well-controlled mesh
ratios ($1.929$ and $1.471$). Figure~\ref{fig: aniapcsf evo strong} shows
short-time faceting of the ellipse under strongly anisotropic densities
($(k,\beta)=(4,0.15)$ and $(6,0.08)$, $N=64$, $\tau=10^{-3}$) through
$t=0.3$, before fixed-mesh edge collapse occurs at later times.

\section{Conclusions}
We have compared five discrete dissipation metrics within an Onsager
variational framework for planar $L^2$-gradient geometric flows. Kernel
characterizations and Loewner-order comparisons clarify how full-velocity
(Dziuk~I, II), vertex-normal (BGN), and edge-normal (Schemes~I, II)
metrics govern tangential motion: the edge-normal metrics impose a weak
$O(\ell^2)$ tangential penalty under smooth refinement while sharing a
common, unconditionally length-decreasing CSF time step with Dziuk and BGN
that is uniquely solvable in $O(N)$ operations on every simple closed
polygon.

Extending the consistent edge-normal metric to constrained, fourth-order,
and anisotropic flows highlights the role of time discretization. The
exact polygonal area constraint reduces to a single scalar quadratic
equation after one $O(N)$ linear factorization, yielding machine-precision
area conservation and small-step energy decay when the metric is positive
definite. For anisotropic CSF, the translation-kernel condition ensures
one-step invertibility and the angular inequality
\eqref{eq:anisotropic-condition} ensures discrete energy decay. For the
frozen-coefficient Willmore step on a regular polygon, explicit tangential
and radial singular steps ($\tau_{\mathrm t}\sim N^{-2}$ and
$\tau_*\to 2r^4$) and a radial energy-growth regime ($\tau>2\tau_*$) reveal
inherent stability limits, while a symmetric dual-length weighting remedies
the mesh-dependent consistency defect of the one-sided bending energy.

Numerical experiments demonstrate approximately second-order spatial
accuracy, area conservation near machine precision, and robust mesh quality
across circular, elliptical, nonconvex, and weakly anisotropic benchmarks.
Future work includes convergence analysis on nonuniform meshes,
energy-stable time integrators for constrained and bending flows, and
extensions to surfaces, surface diffusion~\cite{barrett2007,Bao2021}, and
solid-state dewetting~\cite{bao2017,zhao2021}.

\appendix
\section{Regular-polygon evolution and exact curve distances}\label{app:circles}
Let $\alpha=\pi/N$ and initialize a regular $N$-gon of vertex radius
$r_h^0=1$. On each edge, both endpoint projections of the unit radial
nodal field onto the edge normal equal $\cos\alpha$, so BGN, Scheme~I, and
Scheme~II share the same radial action, while the consistent full-velocity
mass averages adjacent radial vectors to $\cos(2\alpha)\mathbf E_i$. Direct
substitution into \eqref{eq:fulldiscrete} gives the exact CSF radial
recurrence
\begin{equation}\label{eq:csf-radial-step}
  \begin{gathered}
    r_h^{m+1}=\frac{r_h^m}{1+\tau/(a_N(r_h^m)^2)},\\
    a_N=\begin{cases}
      1, & \text{Dziuk scheme I},\\
      (2+\cos(2\alpha))/3, & \text{Dziuk scheme II},\\
      \cos^2\alpha, & \text{BGN and Schemes I, II},
    \end{cases}
  \end{gathered}
\end{equation}
with semidiscrete solution $r_h(t)=\sqrt{1-2t/a_N}$ for $0\leq t<a_N/2$.
For Willmore flow, Proposition~\ref{prop:radial-wf} gives
$r_h^{m+1}=r_h^m/[1-\tau/(2(r_h^m)^4\cos^2\alpha)]$ (for
$\tau<2(r_h^m)^4\cos^2\alpha$ on the positive radial branch) and
semidiscrete radius $r_h(t)=(1+2t/\cos^2\alpha)^{1/4}$.

For a regular $N$-gon $\Gamma_N(r)$ of radius $r>0$ (apothem
$a=r\cos\alpha$, area $P_N=\tfrac12 Nr^2\sin(2\alpha)$) and a concentric
circle $\Gamma(R)$ of radius $R>0$, the exact whole-curve distances used in
Tables~\ref{tab:CSF} and~\ref{tab:will} are
\begin{equation}\label{eq:circle-Hausdorff}
  H(\Gamma_N(r),\Gamma(R)) = \max\{|r-R|,\,|a-R|\},
\end{equation}
and $M(\Gamma_N(r),\Gamma(R))=\pi R^2+P_N-2I_N(r,R)$, where the
intersection area $I_N(r,R)$ is
\begin{equation}\label{eq:circle-manifold}
  I_N(r,R) =
  \begin{cases}
    \pi R^2, & R\leq a,\\
    P_N, & R\geq r,\\
    N\bigl[a^2\tan\delta+R^2(\alpha-\delta)\bigr], & a<R<r,
  \end{cases}
\end{equation}
with $\delta=\arccos(a/R)$ in the crossing case $a<R<r$.

\section{Bending gradient and alternating-mesh consistency}\label{app:bending}
Setting $c_i=\mathbf q_i\cdot\mathbf q_{i-1}$, write
$W_{\mathrm b,h}=\sum_i(\ell_i^{-1}-c_i\ell_i^{-2}\ell_{i-1}^{-1})$.
Treating edge vectors as independent variables, only indices $i$ and $i+1$
depend on $\mathbf q_i$, giving
\begin{equation}\label{eq:bending-edge-gradient}
  \mathbf p_i := \partial_{\mathbf q_i}W_{\mathrm b,h}
  = \left[-\frac{1}{\ell_i^3}+\frac{2c_i}{\ell_i^4\ell_{i-1}}
          +\frac{c_{i+1}}{\ell_{i+1}^2\ell_i^3}\right]\mathbf q_i
   -\frac{\mathbf q_{i-1}}{\ell_i^2\ell_{i-1}}
   -\frac{\mathbf q_{i+1}}{\ell_{i+1}^2\ell_i}.
\end{equation}
By the chain rule, $\nabla_i W_{\mathrm b,h}=\mathbf p_{i-1}-\mathbf p_i$,
which expands directly into the five-point formula
\eqref{eq:bending-gradient}. Moreover, for $r>0$,
$W_{\mathrm b,h}(r\mathbf x)=r^{-1}W_{\mathrm b,h}(\mathbf x)$ gives
\eqref{eq:bending-negative-direction} upon differentiating at $r=1$.

To exhibit the mesh-consistency defect of \eqref{eq:discrete-bending},
sample the unit circle with $N=2K$ vertices and alternating angular gaps
$d_K=2\pi/[K(1+\eta)]$ and $\eta d_K$ ($\eta>0$). For sufficiently large
$K$ (so both gaps are less than $\pi$), adjacent chords
turn by $\pi/K$ at every vertex, giving
\begin{equation}\label{eq:bending-alternating-mesh}
  W_{\mathrm b,h}
  = \frac{K}{2}\bigl(1-\cos(\pi/K)\bigr)
    \left[\frac{1}{\sin(d_K/2)}+\frac{1}{\sin(\eta d_K/2)}\right]
  \to \frac{\pi(1+\eta)^2}{4\eta},
\end{equation}
which disagrees with the exact circle bending energy $\pi$ whenever
$\eta\ne 1$ (e.g., $9\pi/8$ for $\eta=2$). By contrast, under the
symmetric dual-length weighting \eqref{eq:discrete-bending-sym}, every
vertex has $\bar\ell_i=\sin(d_K/2)+\sin(\eta d_K/2)=\pi/K+O(K^{-3})$, so
\begin{equation}\label{eq:bending-alternating-sym}
  W_{\mathrm b,h}^{\mathrm{sym}}
  = 2K\frac{1-\cos(\pi/K)}{\sin(d_K/2)+\sin(\eta d_K/2)}
  \longrightarrow \pi
\end{equation}
for every $\eta>0$. More generally, on any ordered arclength refinement of
a regular $C^3$ curve, the turning angle satisfies
$\varphi_i=|\kappa_i|\bar\ell_i+O(\bar\ell_i^2)$, so
$(1-\cos\varphi_i)/\bar\ell_i=\tfrac12\kappa_i^2\bar\ell_i+O(\bar\ell_i^2)$
forms a consistent Riemann sum for $\tfrac12\int_\Gamma\kappa^2\,\mathrm{d}s$.

\section*{Acknowledgments}
This work is supported by the National Natural Science Foundation of China
(grants 12671530 and 12271414).

\section*{Declaration of competing interest}
The authors declare that they have no known competing financial interests
or personal relationships that could have appeared to influence the work
reported in this paper.

\section*{Data availability}
The computational scripts and data supporting the findings of this study
are available from the corresponding author upon reasonable request.

\section*{Declaration of generative AI and AI-assisted technologies in the manuscript preparation process}
During the preparation of this manuscript, the authors used AI-assisted
tools to support language editing, LaTeX preparation, mathematical
consistency checks, and numerical verification. 

\bibliographystyle{elsarticle-num}
\bibliography{v3jcp_references}
\end{document}